\documentclass[11pt,reqno]{amsart}
\usepackage[a4paper,margin=30mm]{geometry}
\usepackage{amsmath,amssymb,mathtools}
\usepackage{microtype,booktabs}
\usepackage[colorlinks=true,linkcolor=blue,citecolor=blue,urlcolor=blue]{hyperref}
\hypersetup{bookmarksdepth=1}

\newtheorem{theorem}{Theorem}[section]
\newtheorem{proposition}[theorem]{Proposition}
\newtheorem{lemma}[theorem]{Lemma}
\newtheorem{corollary}[theorem]{Corollary}
\theoremstyle{definition}

\theoremstyle{remark}

\numberwithin{equation}{section}
\newcommand{\Q}{\mathbb Q}
\newcommand{\C}{\mathbb C}
\newcommand{\Z}{\mathbb Z}
\newcommand{\PP}{\mathbb P}
\newcommand{\V}{\mathbb V}
\newcommand{\W}{\mathbb W}
\newcommand{\et}{\mathrm{\acute{e}t}}
\DeclareMathOperator{\rk}{rk}
\DeclareMathOperator{\IH}{IH}
\DeclareMathOperator{\IC}{IC}
\DeclareMathOperator{\Sp}{Sp}
\DeclareMathOperator{\GL}{GL}
\DeclareMathOperator{\Gr}{Gr}
\DeclareMathOperator{\Hom}{Hom}
\DeclareMathOperator{\im}{im}
\DeclareMathOperator{\NS}{NS}

\title{The Second Betti Number of Hyperk\"ahler Manifolds in High Dimensions}
\author{Jie Fu}
\address{Jie Fu, Qiuzhen College, Tsinghua University, Beijing, China}
\email{fu-j21@mails.tsinghua.edu.cn}

\author{Shihao Wang}
\address{Shihao Wang, Qiuzhen College, Tsinghua University, Beijing, China}
\email{wangshihao25@mails.tsinghua.edu.cn}

\author{Zhiwei Zheng}
\address{Zhiwei Zheng, Yau Mathematical Sciences Center, Tsinghua University, Beijing, China}
\email{zhengzhiwei@mail.tsinghua.edu.cn}
\date{}
\begin{document}
\begin{abstract}
Let \(X\) be a smooth compact irreducible hyperk\"ahler manifold of complex dimension \(2n\ge20\). We prove that its second Betti number satisfies \(b_2(X)\le23\), with equality if and only if \(X\) is of \(K3^{[n]}\)-type.
\end{abstract}
\maketitle
\tableofcontents

\section{Introduction}\label{sec:introduction}

A compact K\"ahler manifold \(X\) is called \emph{irreducible holomorphic symplectic} (IHS) if it is simply connected and \(H^0(X,\Omega_X^2)\) is spanned by an everywhere nondegenerate holomorphic two-form. We write \(b_j(X)=\dim_\Q H^j(X,\Q)\). In complex dimension two, every IHS manifold is a K3 surface and has \(b_2=22\).

In each complex dimension \(2n\ge4\), Beauville~\cite{Beauville83} constructed two deformation types of IHS manifolds, represented by the Hilbert scheme \(S^{[n]}\) of \(n\) points on a K3 surface \(S\), with \(b_2=23\), and the generalized Kummer variety \(\mathrm{Kum}_n\), with \(b_2=7\). An IHS manifold deformation equivalent to \(S^{[n]}\) is said to be of \(K3^{[n]}\)-type. O'Grady's examples in dimensions six and ten have \(b_2=8\) and \(24\), respectively.

In dimension four, Guan~\cite[Main Theorem]{Guan} proved that \(b_2(X)\le23\) and that equality determines all the Betti numbers of \(X\). Beauville~\cite[Question~4]{Beauville} asked whether equality also determines the deformation type. Using the intersection criterion of Debarre, Huybrechts, Macr\`i and Voisin~\cite[Theorem~1.5]{DHMV}, Fu, Wang and Zheng~\cite[Theorem~1.1]{FWZFourfold} proved that every IHS fourfold with \(b_2(X)=23\) is of \(K3^{[2]}\)-type.

In dimension six, Fu, Wang, Wang and Zheng~\cite[Theorem~1.1]{FWWZ} proved the sharp bound \(b_2(X)\le23\). Fu, Wang and Zheng~\cite[Theorem~1.1]{FWZSixfold} showed that equality characterizes \(K3^{[3]}\)-type. For \(\dim X=2n\ge10\), they also proved the linear bound~\cite[Theorem~1.1]{FWZ}
\[
  b_2(X)\le 8n+13.
\]

In this paper we determine the sharp bound for \(n\ge10\) and characterize the manifolds for which equality holds.

\begin{theorem}\label{thm:main}
Let \(X\) be an IHS manifold of dimension \(2n\ge20\). Then \(b_2(X)\le23\), with equality if and only if \(X\) is of \(K3^{[n]}\)-type.
\end{theorem}

Our approach is closely related to Sawon's programme for classifying IHS manifolds via Lagrangian fibrations~\cite{SawonFibred}. Suppose \(b_2(X)\ge23\). As in the proof of~\cite[Proposition~2.1]{FWZ}, we use the hyperk\"ahler SYZ theorem of Engel and Mauri~\cite[Theorem~1.2]{EM} together with~\cite[Corollary~A.3]{EFGMS} to obtain, after deformation, a Lagrangian fibration \(f\colon X\to B\) with \(X\) projective.

OpenAI~\cite[Proposition~7.6]{OpenAI} proved that \(B\) has only quotient singularities if \(b_2(X)\ge5\). Zhiyu Liu~\cite[Corollary~1.4]{LiuFinite} and Zheng Xu~\cite[Corollary~1.3]{Xu} independently proved this without any restriction on \(b_2(X)\). Liu's theorem~\cite[Theorem~1.2]{Liu} then gives \(B\simeq\PP^n\). For an exposition of the proof of~\cite[Proposition~11.1]{OpenAI}, see Kim~\cite[Theorem~1.1]{KimOpenAI}.

We take a very general deformation of \(f\) preserving a polarization on \(X\), so that \(\rho(X)=2\). Let \(U\subset\PP^n\) be the open set over which \(f\) is smooth and let \(\V\) be the local system on \(U\) with fibres \(H^1(X_x,\Q)\). For a general line \(L\subset\PP^n\), write \(j\colon L^\circ=L\cap U\hookrightarrow L\). Following~\cite{FWZ,FWZFourfold}, we study the parabolic cohomology group
\[
 H^1(L,j_*\V)=T\oplus W_L,
\]
where \(T\) is the transcendental part of \(H^2(X,\Q)\) and \(W_L\) has type \((1,1)\). As \(L\) varies, the spaces \(W_L\) form a local system with finite monodromy (Proposition~\ref{prop:line-cohomology}).

The idea is to use the varying part \(W_L\) to construct a K3 surface whose transcendental cohomology contains the constant part \(T\). Fix a general point \(x\in U\). As \(L\) varies among the lines through \(x\), we evaluate sections arising from \(W_L\) at \(x\). The key step is to show that one of the resulting evaluation maps has a curve as its image, even though the lines depend on \(n-1\) parameters. We then let \(x\) vary and recover the K3 surface from this family of curves. Next we explain more details about this approach, especially the construction of the evaluation map and the K3 surfaces.

We pass to a finite cover of the space of lines through \(x\) to trivialize the local system with fibres \(W_L\). After clearing denominators, classes in \(W_L\) give rise to line bundles on \(f^{-1}(L)\) (Lemma~\ref{lem:eval-lattice}). These line bundles have trivial first Chern class on the common fibre \(X_x\), so restriction to \(X_x\) gives maps to \(\operatorname{Pic}^0(X_x)\). We obtain the evaluation maps by composing with an isogeny \(\operatorname{Pic}^0(X_x)\to A_x\) induced by the polarization, where \(A_x\) is the abelian variety of translations of \(X_x\).

Since \(b_2(X)\ge23\), the discriminant has a divisorial component \(D\) of degree at least two (Proposition~\ref{prop:hyperplanes}). Monodromy around the divisor of lines tangent to \(D\) yields a nonempty root system in \(W_L\) (Lemmas~\ref{lem:line-inertia} and~\ref{lem:line-roots}). If no image were a curve, a cup product argument would force each irreducible component to have type \(\mathrm E_r\) with \(n-1\le r\le8\). Thus for \(n\ge10\) some evaluation map has a curve as its image (Proposition~\ref{prop:curve-selection}).

As \(x\) varies, the tangent directions to these curves determine a surface \(Y\subset(\PP^n)^\vee\). We construct a finite cover \(S_0\to Y\) of degree one or two. For a related construction in the case of compactified relative Jacobians, see Sawon~\cite{SawonJacobiansI,SawonJacobiansII}. By Theorem~\ref{thm:surface-cover} and Proposition~\ref{prop:double-k3}, \(S_0\) is birational to a K3 surface of Picard number one and \(T\) embeds in its transcendental cohomology. Thus \(b_2(X)-2=\dim T\le21\).

If the cover has degree one, \(Y\) is a K3 surface and the generic fibre of \(f\) is a torsor under the Jacobian of the generic hyperplane section of \(Y\). In the proof of Proposition~\ref{prop:degree-one-type}, we show that \(X\) is birational to a moduli space of stable objects on a twisted K3 surface \((Y,\alpha)\) and that this moduli space is of \(K3^{[n]}\)-type.

If the cover has degree two, the K3 surface is a double cover of \(\PP^2\), and the abelian variety of translations of the generic fibre of \(f\) is isogenous to a Prym variety (Proposition~\ref{prop:double-plane}). For the period chosen in Lemma~\ref{lem:prym-periods}, we rule out this isogeny by studying integral vanishing cycles (Proposition~\ref{prym:exclude}).

\medskip
\noindent\textbf{Structure of the paper.}
Section~\ref{sec:model} treats monodromy and parabolic cohomology. We study the ranks of joint evaluation maps in Section~\ref{sec:eval} and the root systems preserved by monodromy in Section~\ref{sec:gauss}. Section~\ref{sec:reconstruction} constructs the surface \(Y\) and its cover. In Section~\ref{sec:k3} we prove the bound for IHS manifolds admitting a Lagrangian fibration (Corollary~\ref{cor:upper-bound}) and determine the deformation type in the degree-one case. Section~\ref{prym:section} treats double planes and completes the proof of Theorem~\ref{thm:main}.

\medskip

\noindent\textbf{Acknowledgements.}
Ruiming Liang and Yang Zhang had previously obtained a uniform upper bound for the second Betti number of IHS manifolds in unpublished work.

\medskip
\noindent\textbf{Use of AI tools.}
We developed the main arguments of this paper over multiple rounds of discussion with GPT-6.2 Astra and GPT-6.3 Astra. We independently checked and finalized the entire manuscript and take full responsibility for its contents.

\section{Lagrangian Fibrations and Parabolic Cohomology}\label{sec:model}

\subsection{Projective deformations}

Let \(f\colon X\to B\) be a Lagrangian fibration on an IHS manifold of dimension \(2n\). Thus \(f\) is a holomorphic surjection with connected fibres onto a normal space and its general fibre is Lagrangian. By~\cite[Corollary~1.3]{Xu}, \(B\) has only quotient singularities. Hence \(B\simeq\PP^n\) by~\cite[Theorem~1.2]{Liu}. In Sections~\ref{sec:model}--\ref{sec:reconstruction} we assume \(n\ge6\) and \(b_2=b_2(X)\ge7\).

\begin{lemma}\label{lem:projective-model}
The fibration \(f\) deforms to a family of Lagrangian fibrations \(f_t\colon X_t\to \PP^n\), where each \(X_t\) is a projective IHS manifold. The periods of the \(X_t\) form an open subset of the locus where the hyperplane pullback and a fixed ample class remain of type \((1,1)\). For very general \(t\), we have \(\rho(X_t)=2\).
\end{lemma}

\begin{proof}
By~\cite[Lemma~3.3 and the paragraph following it]{Liu}, \(f\) admits a projective deformation over \(\PP^n\). On this deformation, let \(H_X\) be an ample class and \(L_X\) the pullback of the hyperplane class. By~\cite[Corollary~A.4 and the preceding paragraph]{EFGMS}, the period map locally identifies the deformations preserving both classes with an open subset of the period domain of \(\langle H_X,L_X\rangle^\perp\). Hence \(\NS(X_t)_\Q=\Q H_X\oplus\Q L_X\) for very general \(t\).
\end{proof}

Let \(f\colon X\to\PP^n\) be a very general member with \(\rho(X)=2\) and \(\sigma\) a holomorphic symplectic form on \(X\). The fibration is equidimensional by~\cite[Theorem~1]{Mat00} and hence flat since \(X\) and \(\PP^n\) are smooth.

\subsection{Monodromy}

Let \(T=\NS(X)_\Q^\perp\subset H^2(X,\Q)\), where the orthogonal complement is taken with respect to the Beauville--Bogomolov--Fujiki form. For a very general period in the domain of Lemma~\ref{lem:projective-model}, the Hodge group of \(T\) is \(\operatorname{SO}(T)\), as in the proof of \cite[Theorem~6.2]{KimLazaMartin}. In particular,
\[
 \operatorname{End}_{\mathrm{HS}}(T)=\Q,\qquad \dim T=b_2-2\ge5 .
\]

Let \(U\subset \PP^n\) be the locus of smooth fibres of \(f\), \(f_U\colon f^{-1}(U)\to U\) its restriction, and \(A\to U\) the abelian scheme of translations of \(f_U\). Write \(\V=R^1(f_U)_*\Q\). Since translations act trivially on first cohomology, \(\V\) is also the variation with fibres \(H^1(A_x,\Q)\).

For a general line \(L\subset \PP^n\), let \(j\colon L^\circ=L\cap U\hookrightarrow L\), and write \(T_s\) for the local monodromy of \(\V|_{L^\circ}\) at \(s\in L\setminus U\).

\begin{lemma}\label{lem:local-monodromy}
The period map of \(f\) is generically finite onto its image. For \(s\in L\setminus U\), \(X_s\) is reduced of type \(\mathrm I\), \(\mathrm{II}\), \(\mathrm{III}\), or \(\mathrm{IV}\).
\begin{enumerate}
\item In type \(\mathrm I\), \(T_s\) is unipotent with \(\rk(T_s-1)=1\).
\item In types \(\mathrm{II}\), \(\mathrm{III}\), and \(\mathrm{IV}\), \(\rk(T_s-1)=2\) and the orders of \(T_s\) are \(6,4,3\), respectively.
\end{enumerate}
In particular, \(-1\) is not an eigenvalue of \(T_s\).
\end{lemma}
\begin{proof}
Since \(\dim T\ge5\) and \(\operatorname{End}_{\mathrm{HS}}(T)=\Q\), the fibration \(f\) is non-isotrivial by~\cite[Lemma~6.3]{KimLazaMartin}. Hence its period map is generically finite onto its image by~\cite[Theorem~1]{Bakker}.

Since \(X\) is projective and \(\rho(X)=2\), the description of the singular fibres follows from~\cite[Corollary~1.2]{KOS}. For the local models and their monodromy, see~\cite[Theorems~5.1.1 and~5.2.1, Propositions~6.2.1--6.2.2]{Kim} and~\cite[\S2.2]{FWZ}.
\end{proof}

By the Zariski--Lefschetz theorem~\cite{Chen}, the meridians around the points of \(L\setminus U\) generate \(\pi_1(U)\).

\begin{lemma}\label{lem:symplectic-subgroup}
Let \((V,\omega)\) be a complex symplectic vector space with \(\dim V\ge8\) and let \(M\subseteq\Sp(V)\) be an algebraic subgroup such that \(M^\circ\) acts irreducibly on \(V\). If \(M\) contains a unipotent element \(g\) with \(\rk(g-1)=1\) or a semisimple element with eigenvalues \(\lambda,\lambda^{-1},1,\ldots,1\), where \(\lambda\ne\pm1\), then \(M^\circ=\Sp(V)\).
\end{lemma}

\begin{proof}
Via \(\omega\), identify \(\mathfrak{sp}(V)\) with \(\operatorname{Sym}^2 V\). The bracket is determined by the derivation rule and \(\{v,w\}=\omega(v,w)\). It suffices to find a nonzero square \(v^2\in\mathfrak m=\operatorname{Lie}(M^\circ)\). Indeed, for \(a,b\in M^\circ v\),
\[
 \{a^2,b^2\}=4\omega(a,b)ab\in\mathfrak m .
\]
Since \(M^\circ\) is connected and acts irreducibly, \(M^\circ v\) is irreducible and spans \(V\). Thus \(\omega(a,b)\ne0\) for a general pair in \(M^\circ v\), so \(ab\in\mathfrak m\) for every pair by closedness. Hence \(\mathfrak m=\operatorname{Sym}^2V\).

If \(g\in M\) is unipotent with \(\rk(g-1)=1\), write \(\im(g-1)=\C v\). Since \(\ker(g-1)=v^\perp\), \(g-1\) is a nonzero multiple of \(v^2\). The powers \(g^k=1+k(g-1)\) are Zariski dense in \(1+\C(g-1)\), so \(g-1\in\mathfrak m\).

Suppose now that \(g\in M\) is semisimple as in the statement and that \(\mathfrak m\) contains no nonzero square. Write
\[
 V=\C v_+\oplus V_0\oplus\C v_-,\qquad
 gv_\pm=\lambda^{\pm1}v_\pm,\quad \omega(v_+,v_-)=1,\quad V_0=V^g .
\]

Write \(v_\pm U_\pm\) for the projections of \(\mathfrak m\) onto \(v_\pm V_0\), and let
\[
 A_\pm=\{u\in V_0:v_\pm u\in\mathfrak m\}\subseteq U_\pm .
\]
The fixed subalgebra \(\mathfrak m^g\subseteq\C v_+v_-\oplus\operatorname{Sym}^2V_0\) preserves \(U_\pm\), since its adjoint action preserves \(\mathfrak m\) and commutes with these projections. The other eigenspaces of \(\operatorname{Ad}_g\) in \(\mathfrak m\) map \(V\) into \(\langle v_+,v_-\rangle+U_++U_-\). This subspace is \(\mathfrak m\)-invariant, so \(U_++U_-=V_0\).

Both \(A_\pm\) are isotropic, since \(\{v_\pm u,v_\pm w\}=\omega(u,w)v_\pm^2\). The \(\lambda^{\pm1}\)-eigenspaces are
\[
 (\operatorname{Sym}^2 V)_{\lambda^{\pm1}}
 =v_\pm V_0\oplus
 \begin{cases}
  \C v_\mp^2 & \text{if }\lambda^3=1,\\
  0 & \text{otherwise}.
 \end{cases}
\]
The projections onto these eigenspaces preserve \(\mathfrak m\). Thus \(\dim U_\pm\le\dim A_\pm+1\). Since \(U_++U_-=V_0\),
\[
 0<\tfrac12\dim V_0-2\le\dim A_\pm\le\tfrac12\dim V_0 .
\]

Suppose an eigenvector \(Z\in\mathfrak m\) has a nonzero \(v_-^2\)-coefficient \(c\). Its eigenvalue is \(\lambda^{-2}\), so
\[
 Z=c v_-^2+c'v_+^2+v_+w,\qquad w\in V_0,
\]
where \(c'\ne0\) requires \(\lambda^4=1\) and \(w\ne0\) requires \(\lambda^3=1\). For \(0\ne u\in A_+\) we obtain
\[
 \{v_+u,\{v_+u,Z\}\}=2c u^2\in\mathfrak m,
\]
a contradiction. Interchanging \(v_+\) and \(v_-\) excludes the \(v_+^2\)-coefficient as well. It follows that
\[
 \mathfrak m=\mathfrak m^g\oplus v_+A_+\oplus v_-A_- .
\]
The subalgebra \(\mathfrak m^g\) preserves \(\C v_-\) and \(A_+\). By isotropy of \(A_+\), \(v_+A_+\) sends \(\C v_-+A_+\) into \(A_+\), while \(v_-A_-\) sends it into \(\C v_-\). Thus \(\C v_-+A_+\) is invariant under \(\mathfrak m\), contrary to irreducibility.
\end{proof}

\begin{proposition}\label{prop:monodromy}
The connected algebraic monodromy group of \(\V\) is \(\Sp_{2n}\). For very general \(x\in U\), the Mumford--Tate group of \(H^1(A_x,\Q)\) is \(\operatorname{GSp}_{2n}\).
\end{proposition}

\begin{proof}
Let \(V=\V_{x,\C}\) for a very general \(x\in U\), and let \(M\subseteq\Sp(V)\) be the Zariski closure of the monodromy image. For fibrations over \(\PP^n\), we give a direct proof of Varvak's irreducibility result \cite[Corollary~4.5]{Varvak}.

If \(V\) were reducible under \(M\), then \(\V_\C\) would admit a nontrivial flat projector \(p\) preserving the Hodge decomposition \cite[Theorem~3 and Remark~4]{Bakker}. If \(p\) and \(\bar p\) both acted by scalars on \(F^1\), then \(p\) would act by scalars on both Hodge summands. Thus \(F^1\) would be \(\ker p\) or \(\im p\), hence flat, contrary to maximal variation. Replacing \(p\) by \(\bar p\) if necessary, we may assume that \(p|_{F^1}\) is nonscalar.

Let \(\mathcal E\) be the flat bundle of \(R^{2n-1}(f_U)_*\C\). Relative hard Lefschetz identifies \(F^1\) with \(F^n\mathcal E\). Choose \(U\subset B'\subset \PP^n\) with \(B'\setminus U\) a smooth divisor and \(\operatorname{codim}_{\PP^n}(\PP^n\setminus B')\ge2\). Write \(j_{B'}:U\hookrightarrow B'\). By Bakker and Schnell \cite[\S2, (2.6)]{BakkerSchnell},
\[
 T_{B'}\simeq\mathcal E^{>-1}\cap (j_{B'})_*F^n\mathcal E ,
\]
where the residues of the Deligne extension \(\mathcal E^{>-1}\) have eigenvalues in \((-1,0]\). By functoriality \(p\) acts on this intersection. Hartogs' theorem extends this action to a nonscalar endomorphism of \(T_{\PP^n}\), whereas the Euler sequence gives \(H^0(\PP^n,\operatorname{End}T_{\PP^n})=\C\).

Since \(\V\) is polarizable and has an integral structure, Andr\'e's theorem~\cite[\S5, Theorem~1]{Andre} implies that \(M^\circ\) is normal in the derived group of the generic Mumford--Tate group. In particular, \(M^\circ\) is semisimple.

If \(M^\circ=1\), the period map on a finite cover of \(L^\circ\) lifts to a bounded realization of Siegel space. The coordinates of the lift extend across the punctures and are constant on the compactification, contrary to maximal variation. In particular, some meridian acts nontrivially.

Write \(V=\bigoplus_i V_i\), grouping the irreducible \(M^\circ\)-summands by isomorphism class. Normality of \(M^\circ\) and irreducibility of \(V\) under \(M\) imply that \(M\) permutes the \(V_i\) transitively. Their common dimension \(d\) is at least two, since otherwise the semisimple group \(M^\circ\) would act trivially on \(V\).

Suppose that a meridian \(g\) cyclically permutes \(a\ge2\) of the \(V_i\). A fixed vector in their sum is determined by its projection to any one of them, as in the proof of~\cite[Proposition~4.5]{FWZ}. Hence Lemma~\ref{lem:local-monodromy} gives
\[
 (a-1)d\le\rk(g-1)\le2 .
\]
Thus \(a=d=2\) and the fixed space on the sum has dimension two. The two maps exchanging the summands are then inverses, so \(-1\) is an eigenvalue of \(g\), a contradiction. Hence every meridian preserves each \(V_i\). The meridians generate a Zariski-dense subgroup of \(M\), so there is only one \(V_i\).

Write \(V=E\otimes\C^m\), where \(M^\circ\) acts irreducibly on \(E\) via \(\rho\) and trivially on \(\C^m\). For a meridian \(g\ne1\), conjugation by \(g\) preserves the isomorphism class of \(E\), so there is a \(P\in\GL(E)\) with \(P\rho(a)P^{-1}=\rho(gag^{-1})\) for \(a\in M^\circ\). Since \((P^{-1}\otimes 1)g\) commutes with \(M^\circ\), Schur's lemma gives \(g=P\otimes Q\) for some \(Q\in\GL_m(\C)\).

Suppose \(m\ge2\). If \(P\) is nonscalar, choose \(v\in E\) and \(\ell\in E^\vee\) with \(\ell(v)=0\) and \(\ell(Pv)=1\). Then for every \(w\in\C^m\),
\[
 (\ell\otimes 1)(g-1)(v\otimes w)=Qw,
\]
so \(\rk(g-1)\ge m\). If both \(P\) and \(Q\) are nonscalar, interchanging the two spaces gives
\[
 2\ge\rk(g-1)\ge\max(\dim E,m)\ge\sqrt{2n}>2 .
\]
If \(P\) is scalar, then \(\dim E\) divides \(\rk(g-1)\) and every eigenvalue multiplicity of \(g\). If \(Q\) is scalar, the same holds for \(m\). Both are impossible by Lemma~\ref{lem:local-monodromy}, since \(\dim E,m\ge2\) and either \(\rk(g-1)=1\) or \(g\) has a simple eigenvalue. Hence \(m=1\).

By Lemmas~\ref{lem:local-monodromy} and~\ref{lem:symplectic-subgroup}, \(M^\circ=\Sp(V)\), so the connected algebraic monodromy group over \(\Q\) is \(\Sp_{2n}\). The generic Mumford--Tate group contains \(\Sp_{2n}\) and the homotheties and preserves the polarization up to a scalar, so it is \(\operatorname{GSp}_{2n}\).
\end{proof}

\subsection{Parabolic cohomology}

We use the perverse normalization of the Hodge module \(\IC_{\PP^n}^H(\V)\), so \(\IH^i(\PP^n,\V)=\mathbb H^{i-n}(\PP^n,\IC_{\PP^n}^H(\V))\).

\begin{lemma}\label{lem:transcendental-cohomology}
There is an isomorphism of Hodge structures \(T\simeq\IH^1(\PP^n,\V)\).
\end{lemma}

\begin{proof}
The weight-two Hodge structure \(T\) is simple since \(h^{2,0}(T)=1\) and \(T\) contains no nonzero rational \((1,1)\)-classes.

Choose a splitting in the decomposition theorem compatible with the Hodge structures~\cite[(5) and Theorem~2.8.1]{deCataldoMiglioriniHodge}. In degree two, the summands of full support are
\[
 H^2(\PP^n,\Q),\qquad \IH^1(\PP^n,\V),\qquad \IH^0(\PP^n,R^2(f_U)_*\Q).
\]
By localization, the kernel of \(H^2(X,\Q)\to H^2(f^{-1}(U),\Q)\) is spanned by divisor classes. Thus restriction is injective on \(T\) and vanishes on the summands supported on proper closed subsets of \(\PP^n\). The projection of \(T\) to \(H^2(\PP^n,\Q)\) vanishes by Hodge type.

Over \(U\), the projection to \(H^0(U,R^2(f_U)_*\Q)\) is restriction to the smooth fibres. Since the fibres are Lagrangian, this projection vanishes on \(T^{2,0}\) and hence on \(T\) by simplicity. Thus \(T\) injects into \(\IH^1(\PP^n,\V)\).

The hyperplane class and the restriction of a relatively ample class give nonzero classes in the other two summands, respectively, so
\[
 b_2-2=\dim T\le\dim\IH^1(\PP^n,\V)\le b_2-2.
\]
In the Leray quotient \(H^1(U,\V)\), the images of \(T\) and \(\IH^1(\PP^n,\V)\) therefore coincide.
\end{proof}

Let \(G=\Gr(2,n+1)\) be the Grassmannian of lines in \(\PP^n\) and \(\PP^n\xleftarrow{p}I\xrightarrow{q}G\) the incidence correspondence. As \(L\) varies in a dense open subset of \(G\), the groups \(H^1(L,j_*\V)\) form a polarized variation of Hodge structures of weight two. Write \(\kappa_L=\sum_{s\in L\setminus U}\rk(T_s-1)\).

\begin{proposition}\label{prop:line-cohomology}
\begin{enumerate}
\item The variation has an orthogonal decomposition
\[
 H^1(L,j_*\V)=T\oplus W_L,
\]
where \(T\) is the constant part and \(W_L\) has Hodge type \((1,1)\). The local system \(\W\) with fibre \(W_L\) has finite monodromy.
\item For \(k=\dim W_L\), we have
\begin{equation}\label{eq:budget}
 b_2-2+k=\dim H^1(L,j_*\V)=\kappa_L-4n.
\end{equation}
\end{enumerate}
\end{proposition}

\begin{proof}
Take a general plane \(P\) and a general line \(L\subset P\), transverse to a stratification for \(\IC_{\PP^n}^H(\V)\). The shifted restrictions are the intersection complexes on \(P\) and \(L\). By weak Lefschetz (affine vanishing for perverse sheaves), restriction induces
\[
 T\simeq\IH^1(\PP^n,\V)\xrightarrow{\ \sim\ }\IH^1(P,\V)
       \hookrightarrow H^1(L,j_*\V)
\]
compatibly with parallel transport. Let \(P\xleftarrow{p_P}I_P\xrightarrow{q_P}P^\vee\) be the incidence of points and lines in \(P\), and write
\[
 K_P=\IC_P^H(\V),\qquad \mathcal R_P=Rq_{P*}p_P^*K_P[1].
\]
On the open set of general lines in \(P\), the zeroth perverse cohomology of \(\mathcal R_P\) corresponds to the variation with fibres \(H^1(L,j_*\V)\). By the decomposition theorem \cite[(4.5.4)]{SaitoMHM}, each constant summand contributes its fibre to
\[
 \mathbb H^{-2}(P^\vee,\mathcal R_P)\simeq\mathbb H^{-1}(P,K_P)=\IH^1(P,\V)\simeq T,
\]
where the first isomorphism follows from the projective bundle formula for \(p_P\). Thus the constant part is \(T\), both on \(P^\vee\) and on \(G\).

For general \(L\), the inverse image \(X_L=f^{-1}(L)\) is smooth by Bertini. Write \(f_L:X_L\to L\). By flatness, derived base change and Matsushita's theorem \cite[Theorem~1.3]{Mat},
\[
 R^if_{L*}\mathcal O_{X_L}\simeq (R^if_*\mathcal O_X)|_L\simeq\Omega_{\PP^n}^i|_L .
\]
Since \(\Omega_{\PP^n}^1|_L\simeq\mathcal O_L(-2)\oplus\mathcal O_L(-1)^{\oplus(n-1)}\), we have \(H^0(L,\Omega_{\PP^n}^2|_L)=0\) and \(h^1(L,\Omega_{\PP^n}^1|_L)=1\). Leray for \(\mathcal O_{X_L}\) gives \(h^{2,0}(X_L)=1\).

The decomposition theorem embeds \(H^1(L,j_*\V)\) into \(H^2(X_L,\Q)\). Since \(h^{2,0}(X_L)=h^{2,0}(T)=1\), we obtain \(W_L^{2,0}=W_L^{0,2}=0\). The monodromy of \(\W\) preserves a definite polarization and a lattice, so it is finite.

Zariski--Lefschetz and Proposition~\ref{prop:monodromy} give \(H^0(L,j_*\V)=0\), hence \(H^2(L,j_*\V)=0\) by duality. Since \((j_*\V)_s=\ker(T_s-1)\), we have, as in the proof of~\cite[Proposition~3.2]{FWZ},
\[
 \dim H^1(L,j_*\V)=-\chi(L,j_*\V)
 =\sum_{s\in L\setminus U}\rk(T_s-1)-4n=\kappa_L-4n.\qedhere
\]
\end{proof}

Write \(W\) for a fibre of \(\W\) and \(H\) for its monodromy group. By Proposition~\ref{prop:line-cohomology}, \(W^H=0\). Fix an \(H\)-invariant positive definite rational inner product \(\langle-,-\rangle\) on \(W\).

Fix a Whitney stratification of \(\PP^n\) adapted to \(\IC_{\PP^n}^H(\V)\), with \(U\) as its open stratum. A line is \emph{transverse} if it avoids the strata of codimension at least two and meets each stratum of codimension one transversely.

\begin{lemma}\label{lem:radon-plane}
Suppose \(W\ne0\). For a general plane \(P\subset \PP^n\), the restriction of \(\W\) to transverse lines in \(P\) is absolutely irreducible, and
\begin{equation}\label{eq:planar}
 \IH^2(P^\vee,\W(1))\simeq T.
\end{equation}
\end{lemma}

\begin{proof}
Along transverse lines, the punctures remain distinct in smooth strata. Local isotopy transports \(\V\) and the parabolic cohomology, so \(\W\) is defined over this open set.

We use the transform \(\mathcal R_P\) of \(K_P\) from the proof of Proposition~\ref{prop:line-cohomology}.

By Zariski--Lefschetz, \(\pi_1(P\cap U)\to\pi_1(U)\) is surjective, so \(\V_\C|_{P\cap U}\) is irreducible. Over \(\C\), Brylinski's Radon transform gives a unique nonconstant simple summand in perverse degree zero, and the other perverse cohomology sheaves are constant \cite[Theorems~5.3 and~5.5]{Brylinski}.

Since \(W\ne0\) and \(T_\C\) is the constant part on the chosen plane, the nonconstant simple summand restricts to \(\W_\C\) on the transverse lines. In particular \(\W\) is absolutely irreducible there, and the rational Hodge module of the summand is \(\IC_{P^\vee}^H(\W)\).

By the projective bundle formula and hard Lefschetz,
\[
 \mathbb H^0(P^\vee,\mathcal R_P)
 \simeq\IH^3(P,\V)\oplus\IH^1(P,\V)(-1)\simeq T(-1)^{\oplus2}.
\]
By Proposition~\ref{prop:monodromy}, Zariski--Lefschetz and duality, \(H^0(L,j_*\V)=H^2(L,j_*\V)=0\). Thus the constant summands occur only in perverse degree zero. Their contribution to \(\mathbb H^0(P^\vee,\mathcal R_P)\) is \(T(-1)\), leaving \(\IH^2(P^\vee,\W)\simeq T(-1)\) from \(\IC_{P^\vee}^H(\W)\). Twisting by \((1)\) gives \eqref{eq:planar}.
\end{proof}

\section{Evaluation of Sections}\label{sec:eval}

\subsection{Evaluation on the lines through a point}

\begin{lemma}\label{lem:lines-through-point}
Let \(D\to\Gr(2,m+1)\) be a finite surjective morphism from a normal integral variety over an algebraically closed field of characteristic zero, with \(m\ge2\). For general \(x\in\PP^m\), the normalization of \(D\times_{\Gr(2,m+1)}\Sigma_x\) is integral, where \(\Sigma_x=\{L\in\Gr(2,m+1):x\in L\}\).
\end{lemma}

\begin{proof}
Let \(I_D\) be the pullback of the universal line to \(D\), with Stein factorization \(I_D\to B'\to\PP^m\). For a general line \(L\), successive applications of \cite[Theorem~1.5]{PoonenSlavov} to the finite map \(B'\to\PP^m\) and its restrictions show that \(B'\times_{\PP^m}L\) is irreducible. A point of \(D\) over \([L]\) gives a section of \(B'\times_{\PP^m}L\to L\). Since \(L\) meets the \'etale locus, \(B'\to\PP^m\) has degree one and is an isomorphism by normality.

The generic fibre of \(I_D\to\PP^m\) is geometrically connected by Stein factorization and geometrically normal since \(I_D\) is normal and the characteristic is zero. For general \(x\), the fibre \(D\times_{\Gr(2,m+1)}\Sigma_x\) is therefore integral and normal.
\end{proof}

Let \(S\) be the connected \(H\)-cover of the open set of general lines that trivializes \(\W\). A marked line is a line together with a lift to \(S\).

\begin{lemma}\label{lem:eval-lattice}
There is an \(H\)-invariant lattice \(\Lambda\) of full rank in \(W\) and, for each marked line \(L\), an injective homomorphism
\[
 \Lambda\hookrightarrow H^0(L\cap U,A|_{L\cap U}).
\]
For each \(s\in\Lambda\), the corresponding sections define a morphism over \(U\) from the incidence variety of marked lines and points of \(U\) to \(A\). The assignment is \(H\)-equivariant.
\end{lemma}

\begin{proof}
Let \(Y=f^{-1}(L)\), \(Y^\circ=f^{-1}(L^\circ)\), and let \(F\) be a smooth fibre of \(Y\to L\). By Bertini we may assume that \(Y\) is smooth. By \eqref{eq:budget}, \(L\setminus U\ne\varnothing\). Thus \(L^\circ\) is affine and Leray gives
\[
 H^1(L^\circ,\V)\simeq
 \ker\bigl(H^2(Y^\circ,\Q)\to H^2(F,\Q)\bigr).
\]
By Leray for \(j\) and~\cite[Main Theorem~(b)]{Peters}, the image of \(H^1(L,j_*\V)\hookrightarrow H^1(L^\circ,\V)\) is \(W_2H^1(L^\circ,\V)\). Since \(Y\) is a smooth compactification of \(Y^\circ\), strictness for the weight filtration identifies this subspace with the image of \(\ker(H^2(Y,\Q)\to H^2(F,\Q))\).

Let \(N_L\) be the span of the classes of the components of the singular fibres. It contains the class of a smooth fibre, since all fibres are linearly equivalent. Localization gives an exact sequence
\[
 0\longrightarrow N_L \longrightarrow
 \ker\bigl(H^2(Y,\Q)\longrightarrow H^2(F,\Q)\bigr)
 \longrightarrow H^1(L,j_*\V)\longrightarrow 0
\]
compatible with parallel transport over the open set of general lines.

Choose a splitting in the category of polarizable variations of Hodge structures. On a marked line, denote by \(i:W\to H^2(Y,\Q)\) the resulting lift. Let \(\mathcal Y\to S\) be the family of inverse images of marked lines and \(\overline{\mathcal Y}\) a smooth projective compactification. By the global invariant cycle theorem~\cite[Theorem~33]{CharlesSchnell},
\[
 i(W)\subseteq\im\bigl(H^2(\overline{\mathcal Y},\Q)\longrightarrow H^2(Y,\Q)\bigr).
\]
The classes in \(i(W)\) have type \((1,1)\) and lift to Hodge classes on \(\overline{\mathcal Y}\) by semisimplicity.

Choose an \(H\)-invariant lattice \(\Lambda_0\) of full rank in \(W\). Applying the Lefschetz \((1,1)\) theorem to a basis of \(\Lambda_0\) and clearing denominators, we obtain a homomorphism \(a:\Lambda_0\to\operatorname{Pic}(\mathcal Y)\) such that \(c_1(a(s)|_Y)=N i(s)\) for some fixed integer \(N>0\). In additive notation, the homomorphism
\[
 s\longmapsto \sum_{h\in H} h\cdot a(h^{-1}s)
\]
is \(H\)-equivariant and lifts \(N|H|i\). We take \(\Lambda=N|H|\Lambda_0\).

The bundles restrict to line bundles with \(c_1=0\) on the fibres over \(U\), since these fibres have torsion-free integral cohomology. They therefore give sections of \(A^\vee\). The polarization \(A\to A^\vee\) gives an isogeny \(A^\vee\to A\) whose composite with the polarization is multiplication by an integer.

If the section corresponding to \(s\) is zero, some power of its line bundle is trivial on the geometric generic fibre of \(Y\to L\). By Hilbert~90, the same power is trivial on the generic fibre, which is proper and geometrically integral. A rational trivialization defines a vertical divisor on \(Y\). Thus \(i(s)\in N_L\), so \(s=0\).
\end{proof}

For general \(x\in U\), let \(\Sigma_x=\PP(T_x\PP^n)\subset G\) be the space of lines through \(x\). Let \(\pi_x:D_x\to\Sigma_x\) be the normalization of \(\Sigma_x\) in the restriction of \(S\) to the general lines through \(x\).

Let \(\mathcal D\) be the universal line over the normalization of \(G\) in \(\C(S)\), restricted over \(U\). For \(s\in\Lambda\), evaluating the sections of Lemma~\ref{lem:eval-lattice} at \(x\) defines a rational map \(e_s:D_x\dashrightarrow A_x\).

For \(\xi\in T_x\PP^n\) and \(y\in X_x\), choose \(\widetilde\xi\in T_yX\) with \(df_y(\widetilde\xi)=\xi\). Since \(X_x\) is Lagrangian, \(v\mapsto\sigma_y(v,\widetilde\xi)\) on \(T_yX_x\) is independent of the lift. We identify \(\xi\) with the resulting invariant one-form on \(A_x\).

\begin{lemma}\label{lem:eval-differential}
Over a dense open subset \(U'\subset U\), the fibres \(D_x\) are integral and all \(e_s\) extend to \(U'\)-morphisms \(\mathcal D|_{U'}\to A|_{U'}\). For \(s,t\in\Lambda\) and \(h\in H\),
\[
 e_{s+t}=e_s+e_t,\qquad e_{hs}(hz)=e_s(z).
\]
If \(z\in D_{x,\mathrm{reg}}\) and \(\pi_x(z)=[\xi]\), then
\begin{equation}\label{eq:evaluation}
 (e_s^*\xi)_z=0 .
\end{equation}
For very general \(x\), we have \(\dim e_s(D_x)>0\) for every \(s\ne0\).
\end{lemma}

\begin{proof}
By generic flatness and the proof of Lemma~\ref{lem:lines-through-point}, \(\mathcal D\to U\) is flat with geometrically integral normal fibres \(D_x\) over a dense open subset of \(U\).

Fix a very general \(x\) and consider \(e_s:D_x\dashrightarrow A_x\) from Lemma~\ref{lem:eval-lattice}. Over the universal line of a smooth projective model of \(S\), choose a multisection of the pulled-back fibration. On a common resolution let \(p\) be the projection to the universal line and \(q_0,q_s\) the maps to \(X\) defined by the multisection and its translate by \(s\), respectively. Write
\[
 \tau=\frac{1}{\deg p}\operatorname{Tr}_p(q_s^*\sigma-q_0^*\sigma).
\]

At a general point of a branch divisor the cover has local equation \(u=t^a\). For \(j\ge0\), \(\operatorname{Tr}(t^j)\) is \(a u^{j/a}\) if \(a\mid j\) and zero otherwise. Since \(\operatorname{Tr}(t^j\,dt)=d\operatorname{Tr}(t^{j+1})/(j+1)\), this trace is also regular. Thus \(\tau\) is regular in codimension one, hence on the smooth universal line.

On the unramified locus choose local cotangent coordinates \((x_i,z_i)\) with \(\sigma=\sum_i dz_i\wedge dx_i\). If \(\sum_i u_i\,dx_i\) is a local lift of the section, translation sends \(z_i\) to \(z_i+u_i\), so \(\tau=\sum_i du_i\wedge dx_i\). For \(v\in T_zD_x\) and a fibre tangent vector \(w\) of the universal line projecting to \(\xi\in T_x\PP^n\), this gives
\[
 \tau(v,w)=\sum_i du_i(v)\,dx_i(\xi)=(e_s^*\xi)(v).
\]
Since the universal line is a projective bundle with fibre \(\PP^1\), every holomorphic two-form on it is pulled back from the base. Thus \(\tau(v,w)=0\).

On a resolution of the graph of \(e_s\), \eqref{eq:evaluation} extends by continuity, since the line \(\C\xi\) is the fibre of the tautological bundle on \(\Sigma_x\). If a fibre over \(D_x\) had positive-dimensional image in \(A_x\), a complete curve in that fibre would map nontrivially to \(A_x\). Since \(A_x\) is simple by Proposition~\ref{prop:monodromy}, that curve generates \(A_x\) up to translation. The pullback of \(\xi\) to the curve is therefore nonzero, contrary to \eqref{eq:evaluation}.

The graph of \(e_s\) is now finite and birational over the normal variety \(D_x\), so \(e_s\) is a morphism.

If \(e_s\) were constant on general fibres over \(U\), equivariance would give \(e_{hs}=e_s\) there for all \(h\in H\). By Lemma~\ref{lem:eval-lattice}, \(hs=s\), so \(s=0\) since \(W^H=0\). Since \(\Lambda\) is countable, for very general \(x\) all \(e_s\) with \(s\ne0\) are nonconstant.

Choose a basis \(s_1,\ldots,s_k\) of \(\Lambda\) and take the closure of the graph of \((e_{s_1},\ldots,e_{s_k})\) in \(\mathcal D\times_U A^k\). Over a smaller dense open subset, the fibres are geometrically integral and contain the original graphs as dense open subsets. For very general \(x\) the projection to \(D_x\) is an isomorphism.

The locus of positive-dimensional fibres of the projection to \(\mathcal D\) is proper over \(U\) and does not dominate it. Over a dense open subset \(U'\subset U\) disjoint from this image, the projection is finite and birational, hence an isomorphism by normality. Addition gives the remaining evaluations. The identity \eqref{eq:evaluation} extends by density to the relative smooth locus.
\end{proof}

To evaluate finitely many vectors in \(W\), we first multiply them by a common positive integer so that they lie in \(\Lambda\). The pullbacks of one-forms extend \(\Q\)-linearly to \(W\).

\begin{proposition}\label{prop:evaluation}
Let \(x\in U\) be very general and \(s\in\Lambda\setminus\{0\}\). Write \(Z_s=e_s(D_x)\) and \(H_s=\operatorname{Stab}_H(s)\). Let \(T^*_{Z_s}A_x\) be the conormal variety of \(Z_s\). The map \((e_s,\pi_x)\) induces an isomorphism
\[
 D_x/H_s\xrightarrow{\ \sim\ }\bigl(\PP(T^*_{Z_s}A_x)\bigr)^\nu .
\]
Here \(\nu\) denotes normalization. The conormal Gauss map to \(\Sigma_x\) has degree \([H:H_s]\).
\end{proposition}

\begin{proof}
At a general point of \(D_x\), the differential of \(e_s\) surjects onto the tangent space to \(Z_s\). By \eqref{eq:evaluation} and equivariance, \((e_s,\pi_x)\) induces a morphism \(D_x/H_s\to\PP(T^*_{Z_s}A_x)\). It is proper with finite fibres since \(D_x/H_s\to\Sigma_x\) is finite, and surjective since both varieties are irreducible of dimension \(n-1\).

Choose a lift \(z\in D_x\) of a general point of \(\Sigma_x\). The points in the fibre of \(D_x/H_s\) are represented by \(h^{-1}z\), where \(h\) runs through representatives of \(H/H_s\), and \(e_s(h^{-1}z)=e_{hs}(z)\). For distinct \(t,u\in Hs\), the evaluations differ at a general lift since \(e_t-e_u=e_{t-u}\) is nonconstant. Hence the map to \(\PP(T^*_{Z_s}A_x)\) is birational. As \(D_x/H_s\) is normal, this proves the isomorphism. The conormal Gauss map has degree
\[
 \deg(D_x/H_s\to\Sigma_x)=[H:H_s]=|Hs|.\qedhere
\]
\end{proof}

\subsection{Intersection cohomology for lines through a point}

\begin{proposition}\label{prop:star}
Over a dense open subset of \(U\), the variations with fibres \(\IH^1(\Sigma_x,\W(1))\) and \(\IH^3(\Sigma_x,\W(1))\) are direct summands of
\[
 \bigl(\IH^2(\PP^n,\V)(1)\otimes\Q_U\bigr)\oplus\V,
 \qquad
 \bigl(\IH^4(\PP^n,\V)(1)\otimes\Q_U\bigr)\oplus\V(-1),
\]
respectively.
\end{proposition}

\begin{proof}
Write \(K_{\PP^n}=\IC_{\PP^n}^H(\V)\) and \(K_G=\IC_G^H(\W)\). On a general line \(L\), the group \(H^1(L,j_*\V)\) occurs in degree \(1-n-(n-1)=-\dim G\) of \(Rq_*p^*K_{\PP^n}[n-1]\). Thus \(\W[\dim G]\) is a summand of its zeroth perverse cohomology over the open set of general lines by Proposition~\ref{prop:line-cohomology}(1).

Since \(p\) is smooth of relative dimension \(n-1\), \(p^*K_{\PP^n}[n-1]\) is a polarizable Hodge module. The decomposition theorem for the projective map \(q\) gives \(K_G\) as a direct summand of \(Rq_*p^*K_{\PP^n}[n-1]\) in \(D^b\operatorname{MHM}(G)\) \cite[(4.5.4)]{SaitoMHM}.

Apply \(Rp_*q^*\) to the splitting. Away from the diagonal, a pair of distinct points determines the line. Over \((x,x)\), the fibre is \(\Sigma_x\). Thus
\[
 I\times_G I\simeq \operatorname{Bl}_{\Delta_{\PP^n}}(\PP^n\times \PP^n).
\]
Write \(\beta\) for the blow-up map and \(p_1,p_2\) for the projections of \(\PP^n\times \PP^n\). Base change and the projection formula give
\[
 Rp_*q^*Rq_*p^*K_{\PP^n}\simeq Rp_{1*}(p_2^*K_{\PP^n}\otimes R\beta_*\Q^H).
\]
Over \(U\), the coefficients are smooth along the centre, and the blow-up formula gives
\[
 \bigl(Rp_*q^*Rq_*p^*K_{\PP^n}\bigr)|_U
 \simeq R\Gamma(\PP^n,K_{\PP^n})\otimes\Q_U^H
 \oplus\bigoplus_{i=1}^{n-1}\V^H[n-2i](-i),
\]
where a variation without a shift is placed in ordinary degree zero.

Pull back a stratification for \(K_G\) by the smooth map \(q\). By generic smoothness the fibre of \(p\) over a general \(x\in U\) meets each stratum transversely. Thus
\[
 K_G|_{\Sigma_x}[-(n-1)]\simeq\IC_{\Sigma_x}^H(\W).
\]
Thus \(\IH^j(\Sigma_x,\W)\) occurs in degree \(j-2(n-1)\) of \(Rp_*q^*K_G\), hence in degree \(j-(n-1)\) of the unshifted complex in the blow-up formula. The constant term contributes \(\IH^{j+1}(\PP^n,\V)\), and an exceptional summand contributes only if \(2i-n=j-(n-1)\), or equivalently \(2i=j+1\). For \(j=1,3\) we obtain \(\V(-1)\) and \(\V(-2)\), respectively, before twisting by \((1)\).
\end{proof}

For the rest of this section and in Subsection~\ref{sec:ranks}, write \(m=n-1\) and \(V=\V_x\). Let \(\theta\) be the class of a relative polarization of \(A\). On a projective resolution \(\rho:R_x\to D_x\), let
\[
 h=(\pi_x\rho)^*c_1(\mathcal O_{\Sigma_x}(1)),\qquad
 \mathcal R_x^\bullet=\im\bigl(H^\bullet(D_x,\Q)\xrightarrow{\rho^*}H^\bullet(R_x,\Q)\bigr).
\]
We take cup products in this subring of \(H^\bullet(R_x,\Q)\). For \(a\in V\) and \(s\in\Lambda\), write
\[
 a_s=(e_s\rho)^*a,\qquad \eta_s=(e_s\rho)^*\theta.
\]
Addition on \(A_x\) pulls each class \(a\in V\) back to \(\operatorname{pr}_1^*a+\operatorname{pr}_2^*a\), so \(a_s\) is linear in \(s\). Since \(\theta\in\bigwedge^2 V\), the class \(\eta_s\) is quadratic in \(s\). Both extend to \(s\in W\).

\begin{lemma}\label{lem:cup-products}
Over a dense open subset of \(U\), the spaces \(\mathcal R_x^3\) form a local system \(\mathcal R^3\). Let \(\mathcal M=\Hom_H(W(1),\mathcal R^3)\).
\begin{enumerate}
\item The space of morphisms of rational local systems \(\V(-1)\to\mathcal M\) is spanned by
\[
 a\longmapsto\bigl(s\longmapsto h a_s\bigr).
\]
This morphism is nonzero if \(W\ne0\).
\item Every morphism of rational local systems \(\V^{\otimes3}\to\mathcal M\) vanishes on \(H^{1,0}(A_x)^{\otimes3}\) after complexification.
\end{enumerate}
\end{lemma}

\begin{proof}
Take an \(H\)-equivariant projective resolution of \(\mathcal D\) over the common open set of Lemma~\ref{lem:eval-differential}. After shrinking the base it restricts to resolutions \(\rho:R_x\to D_x\) on the fibres.

Choose compatible stratifications and restrict to a dense open set over which the families are stratified locally trivial. The two maps
\[
 H^j(R_x,\Q)\xleftarrow{\ \rho^*\ } H^j(D_x,\Q)
 \longrightarrow\IH^j(D_x,\Q)
\]
commute with parallel transport and the \(H\)-action. They have the same kernel by \cite[Theorem~1.7]{Weber}, since \(D_x\) is equidimensional and \(\rho\) is proper and surjective with smooth source. Thus \(\mathcal R^j\) embeds in the local system with fibres \(\IH^j(D_x,\Q)\).

The pullbacks by \(e_s\rho\) commute with transport and factor through \(H^j(D_x,\Q)\).

Finite direct image commutes with intermediate extension, so
\[
 \Hom_H(W(1),\IH^3(D_x,\Q))\simeq\IH^3(\Sigma_x,\W(1)).
\]
Indeed, write \(\varphi:W(1)\to\W(1)_L\) for a marking of \(L\). Let \(g\in H\) act by \(g\varphi=\varphi g^{-1}\) on markings and by inverse pullback on cohomology, so \(g a_s=a_{gs}\). The assignment
\[
 \ell\longmapsto\bigl[s\longmapsto(\varphi\longmapsto\ell(\varphi s))\bigr]
\]
identifies \(\W(1)_L^\vee\) with \(\Hom_H(W(1),((\pi_x)_*\Q)_L)\) on the open set of general lines through \(x\). The invariant inner product identifies \(\W(1)_L^\vee\) with \(\W(1)_L\). Both identifications are defined over the incidence variety and commute with transport in \(x\).

By Proposition~\ref{prop:star}, we have an inclusion of local systems
\[
 \mathcal M\hookrightarrow
 \bigl(\IH^4(\PP^n,\V)(1)\otimes\Q_U\bigr)\oplus\V(-1).
\]
Restriction to a dense open subset preserves the monodromy image. By Proposition~\ref{prop:monodromy} and Schur's lemma, the space in (1) has dimension at most one.

Since \(h\) is defined on the family, the map in (1) commutes with parallel transport. If \(0\ne s\in\Lambda\) and \(h a_s=0\) for all \(a\in V\), expanding \(\theta\) into products of degree-one classes gives \(h\eta_s=0\). For very general \(x\), \(e_s\) is nonconstant by Lemma~\ref{lem:eval-differential}, and \(h\) has a semipositive representative positive on a dense open set, so
\[
 \int_{R_x}\eta_s h^{m-1}>0 .
\]

For (2), let \(t\in\C^*\) act by \(t\) on \(H^{1,0}(A_x)\) and \(t^{-1}\) on \(H^{0,1}(A_x)\). These complementary subspaces are Lagrangian, so this torus lies in \(\Sp(V_\C)\). By Zariski density, the composite of any morphism in (2) with the inclusion above intertwines the torus actions. The subspace \(H^{1,0}(A_x)^{\otimes3}\) has weight \(3\), whereas the target has weights among \(0,1,-1\).
\end{proof}

\subsection{Ranks of joint evaluation maps}

Fix a very general \(x\in U\) and consider a decomposition
\[
 W=\bigoplus_i U_i
\]
into nonzero rational subspaces permuted by \(H\). For a basis \(\mathcal B_i\) of \(U_i\cap\Lambda\), let \(d_i\) be the dimension of the image of the joint evaluation \(D_x\to\prod_{t\in\mathcal B_i}A_x\). At a general point of \(D_x\), the common kernel of the differentials \(de_t\), \(t\in\mathcal B_i\), has codimension \(d_i\). In particular, \(d_i\) is independent of the basis.

\begin{proposition}\label{cup:blocks}
For each \(i\),
\[
 d_i=1\qquad\text{or}\qquad d_i=n-1\le\dim U_i.
\]
\end{proposition}

\begin{proof}
Choose positive definite rational tensors \(q_i\in\operatorname{Sym}^2 U_i\) such that \(gq_i=q_j\) whenever \(gU_i=U_j\). For instance, take the inverses of the restrictions of \(\langle-,-\rangle\). In a rational basis \(t_j\) of \(U_i\) diagonalizing \(q_i\), write \(q_i=\sum_j \gamma_j t_j^2\) with \(\gamma_j>0\). For \(a,b\in V\), let
\[
 Q_i(a\wedge b)=\sum_j \gamma_j a_{t_j}b_{t_j},\qquad
 \Theta_i=Q_i(\theta)=\sum_j \gamma_j\eta_{t_j}.
\]
These classes depend linearly on \(q_i\). Represent \(\theta\) by a translation-invariant positive form. Since \(\gamma_j>0\) for all \(j\), the induced form on \(R_x\) representing \(\Theta_i\) is semipositive with kernel \(\bigcap_{t\in\mathcal B_i}\ker d(e_t\circ\rho)\). The form representing \(h\) is positive on a dense open set, so for \(0\le j\le d_i\) we have
\[
 \Theta_i^{d_i+1}=0,\qquad
 \int_{R_x}\Theta_i^j h^{m-j}>0.
\]

Since \(H\) permutes the \(q_i\), the maps \(w\mapsto\Theta_i a_w\) on the \(U_i\) extend to an \(H\)-equivariant map on \(W\). Varying \(a\) gives a morphism \(\V(-1)\to\mathcal M\). By Lemma~\ref{lem:cup-products}(1), there is a common scalar \(\lambda\) such that \(\Theta_i a_w=\lambda h a_w\) for all \(w\in U_i\).
Writing \(\theta\) as a sum of products of one-forms, we obtain \(\Theta_i\eta_{t_j}=\lambda h\eta_{t_j}\) for each \(j\). Hence
\[
 \Theta_i^2=\sum_j \gamma_j\Theta_i\eta_{t_j}=\lambda h\Theta_i .
\]

By Lemma~\ref{lem:eval-differential}, \(d_i\ge1\). Suppose \(d_i\ge2\). Pairing with \(h^{m-2}\) gives \(\lambda>0\). Taking successive powers of \(\Theta_i\), we obtain
\[
 \int_{R_x}\Theta_i^m=\lambda^{m-1}\int_{R_x}\Theta_i h^{m-1}>0,
\]
so \(d_i=m\).

For \(a,b,c\in V\), the maps \(w\mapsto Q_i(a\wedge b)c_w\) on the \(U_i\) together give an \(H\)-equivariant map on \(W\), hence a morphism \(\V^{\otimes3}\to\mathcal M\). For \(a,b,c\in H^{1,0}(A_x)\), Lemma~\ref{lem:cup-products}(2) gives
\[
 Q_i(a\wedge b)c_w=0.
\]
Since \(R_x\) is smooth and projective, the corresponding holomorphic three-form vanishes identically. As \(c\) varies in \(H^{1,0}(A_x)\) and \(w\) in \(U_i\), the \(c_w\) span the cotangent space at a general point because \(d_i=m\). Since \(m>2\), we obtain \(Q_i(a\wedge b)=0\).

The maps \(a\mapsto a_{t_j}\) commute with parallel transport in \(x\), so \(\ker Q_i\) is monodromy invariant. Its complexification contains \(\bigwedge^2 H^{1,0}(A_x)\), hence the entire primitive part of \(\bigwedge^2 V_\C\) by irreducibility under \(\Sp(V_\C)\).

For \(0\ne a\in H^{1,0}(A_x)\), projection onto \(\C\theta\) along the primitive part gives the identity in \(H^2(R_x,\C)\)
\begin{equation}\label{cup:positive}
 \sum_j \gamma_j\mathrm i\,a_{t_j}\bar a_{t_j}
 =\frac{\int_{A_x}\mathrm i\, a\bar a\,\theta^{n-1}}
        {\int_{A_x}\theta^n}\,\Theta_i .
\end{equation}
Since the coefficient of \(\Theta_i\) is positive and \(\int_{R_x}\Theta_i^m>0\), the semipositive form on the left has rank \(m\) at a general point. Thus for any fixed \(a\ne0\) the \(a_{t_j}\) span the cotangent space there, so \(\dim U_i\ge m\).
\end{proof}

\section{Root Systems and Evaluation Maps}\label{sec:gauss}

\subsection{Discriminant hyperplanes}

\begin{lemma}\label{lem:hyperplane-translation}
Let \(F\subset \PP^n\) be a line cut out by \(n-1\) hyperplane components of the discriminant, and let \(K=\C(F)\). There is a smooth commutative subgroup scheme \(\mathcal H\subset\operatorname{Aut}_{X_F/F}\) with connected generic fibre and
\[
 \operatorname{Lie}\mathcal H=\Omega_{\PP^n}^1|_F,
 \qquad \operatorname{Lie}\mathcal H_K^{\mathrm{aff}}=N^*_{F/\PP^n}|_K,
\]
where \(\mathcal H_K^{\mathrm{aff}}\) is the maximal connected affine subgroup. The quotient \(E=\mathcal H_K/\mathcal H_K^{\mathrm{aff}}\) is an elliptic curve with \(\operatorname{Lie}E=\Omega^1_{K/\C}\).
\end{lemma}

\begin{proof}
Since \(f\) is flat and projective, graphs identify \(\operatorname{Aut}_{X/\PP^n}\) with an open subscheme of the relative Hilbert scheme of \(X\times_{\PP^n} X\). In particular it is separated and locally of finite type over \(\PP^n\). By \cite[Theorem~4.8 and Remark~4.10]{KimAut}, the symplectic form induces an injective morphism of linear schemes
\[
 T^*\PP^n\hookrightarrow\operatorname{Lie}\operatorname{Aut}_{X/\PP^n}
\]
which is an isomorphism over \(U\). It is a closed immersion since the corresponding map of coherent sheaves is surjective on fibres, hence surjective by Nakayama's lemma. We choose the sign so that the infinitesimal action of \(\alpha\in T_b^*\PP^n\) satisfies
\begin{equation}\label{eq:hamiltonian-action}
 \iota_{v_\alpha}\sigma=f^*\alpha\quad\text{in }\Omega_X^1|_{X_b}.
\end{equation}
This identity holds on the whole scheme-theoretic fibre, since the map is induced by \(df^*\) followed by the inverse of contraction with \(\sigma\) on \(X\).

Choose a morphism \(g\colon\operatorname{Spec}K[[u]]\to\PP^n\) mapping the generic point into \(U\) and restricting at \(u=0\) to the canonical morphism \(\operatorname{Spec}K\to F\hookrightarrow\PP^n\). Write \(\mathcal G\) for the schematic closure of the generic translation group in the pullback of the relative automorphism scheme. By \cite[Proposition~2.42]{KimAut}, \(\mathcal G\) is smooth and \(\operatorname{Lie}\mathcal G\) is the closure of its generic fibre. Let \(\mathcal H_K=(\mathcal G\times_{K[[u]]}K)^\circ\) be the identity component of the special fibre. Since \(g^*T^*\PP^n\) is closed and flat over \(K[[u]]\), we obtain
\[
 \operatorname{Lie}\mathcal G=g^*T^*\PP^n,\qquad
 \operatorname{Lie}\mathcal H_K=\Omega^1_{\PP^n}|_K .
\]

The schematic closure \(\mathcal H\) of \(\mathcal H_K\) in \(\operatorname{Aut}_{X_F/F}\) is of finite type, since the graphs of the automorphisms in \(\mathcal H_K\) have the same Hilbert polynomial. It is flat over the smooth curve \(F\). The generic fibres of \(\mathcal H\) and \(\mathcal H\times_F\mathcal H\) are therefore schematically dense, so inversion and multiplication restrict to \(\mathcal H\) and make it a commutative group scheme. Flatness and smoothness of the fibres in characteristic zero give smoothness over \(F\).

Both \(\operatorname{Lie}\mathcal H\) and \(\Omega_{\PP^n}^1|_F\) are flat closed subschemes of the relative Lie algebra with the same generic fibre, so they agree.

On an affine chart write \(F=\{\ell_1=\cdots=\ell_{n-1}=0\}\). For each \(i\), choose an irreducible component of the critical locus dominating \(\{\ell_i=0\}\). At a general point \(y\) of this component, generic smoothness and \(\rk df_y\le n-1\) imply
\[
 \im df_y=T_{f(y)}\{\ell_i=0\},\qquad df_y^*(d\ell_i)=0.
\]
The second equality holds on the closure in this chart. By properness, the closure maps onto the hyperplane, so \(v_{d\ell_i}\) vanishes at some \(y_i\in X_{\overline K}\).

Since \(X_{\overline K}\) is proper and connected and the action is faithful, \(\operatorname{Stab}_{\mathcal H_{\overline K}}(y_i)\) is affine by \cite[Lemma~A.1.5]{Kim}. Its identity component lies in \(\mathcal H_{\overline K}^{\mathrm{aff}}\) by commutativity. Thus
\[
 N^*_{F/\PP^n}|_K=\langle d\ell_1,\ldots,d\ell_{n-1}\rangle_K
 \subset \operatorname{Lie}\mathcal H_K^{\mathrm{aff}}.
\]

Suppose \(\mathcal H_K\) is affine. After a finite extension \(K'=\C(F')\), with \(F'\) smooth and projective, we have
\[
 \mathcal H_{K'}\simeq\mathbb G_a^r\times\mathbb G_m^{n-r},
 \qquad X_K(K')\ne\varnothing .
\]
The map \(\Omega_{\PP^n}^1|_K\otimes_K K'\to\Omega^1_{K'/\C}\) is surjective. Choose a one-dimensional factor \(H'\) of \(\mathcal H_{K'}\) in this decomposition and \(v\in\operatorname{Lie}H'\) with nonzero image \(\omega\in\Omega^1_{K'/\C}\). The orbit map of \(H'\) through a \(K'\)-point of \(X_K\) induces a rational map
\[
 \psi:\PP^1\times F'\dashrightarrow X.
\]
By \eqref{eq:hamiltonian-action}, contracting \(\psi^*\sigma\) with the invariant vector field on \(H'\) defined by \(v\) gives the pullback of \(\omega\). This contradicts \(H^0(\PP^1\times F',\Omega^2)=0\), since \(\psi^*\sigma\) extends across the indeterminacy locus on the smooth surface.

It follows that \(\dim\mathcal H_K^{\mathrm{aff}}=n-1\), so \(\operatorname{Lie}\mathcal H_K^{\mathrm{aff}}=N^*_{F/\PP^n}|_K\). By Chevalley's theorem the quotient \(E\) is an elliptic curve, and the conormal sequence identifies \(\operatorname{Lie}E\) with \(\Omega^1_{K/\C}\).
\end{proof}

\begin{lemma}\label{lem:elliptic-trace}
Let \(f_S:S\to F\) be the relatively minimal elliptic surface with section and generic fibre \(E\) as in Lemma~\ref{lem:hyperplane-translation}. There is an inclusion of Hodge structures
\[
 T\hookrightarrow H^2(S,\Q).
\]
\end{lemma}

\begin{proof}
Let \(q:\mathcal H_K\to E\) be the quotient. Choose a point \(z\) of \(X_K\) over a finite extension of \(K\) and a lift \(\gamma\) of the generic point of \(E\) over a finite extension of \(K(E)\). Take a smooth projective model \(Z\) of a common finite extension \(M/K(E)\) on which both maps
\[
 S\xleftarrow{\,p_S\,}Z\xrightarrow{\,p_X\,}X
\]
are morphisms. Here \(p_S\) is induced by \(q(\gamma)\) and \(p_X\) by \(\gamma\cdot z\). Write \(h=f_S p_S\).

For a rational coordinate \(t\) on \(F\), let \(\bar u\) be the invariant vector field on \(E\) corresponding to \(dt\in\operatorname{Lie}E\). The \(K\)-derivation \(\bar u\) of \(K(E)\) extends uniquely to a \(K\)-derivation \(u\) of \(M\) by separability. Since \(z\) is defined over a finite extension of \(K\), \(dz(u)=0\).

At the generic point of \(Z\), let
\[
 \alpha=dR_{\gamma^{-1}}(d\gamma(u))\in\operatorname{Lie}\mathcal H_K\otimes_K M,
\]
where \(R_{\gamma^{-1}}\) denotes right translation. Differentiating \(p_S=q(\gamma)\) and \(p_X=\gamma\cdot z\) gives \(dq_1(\alpha)=dt\) and \(dp_X(u)=v_\alpha\). Since \(dq_1\) restricts covectors to \(F\), \eqref{eq:hamiltonian-action} gives
\[
 \iota_u p_X^*\sigma=h^*dt\quad\text{in }\Omega^1_{M/\C}.
\]

As \(\Omega^1_{M/\C}=M\otimes_{K(E)}\Omega^1_{K(E)/\C}\), we have
\[
 \iota_{\bar u}\operatorname{Tr}_{M/K(E)}(p_X^*\sigma)
 =\operatorname{Tr}_{M/K(E)}(\iota_u p_X^*\sigma)
 =(\deg p_S)f_S^*dt\ne0 .
\]
On the finite \'etale locus of \(p_S\), \((p_S)_*\) agrees with the trace on holomorphic two-forms, since both are given by summing over the local branches. Thus \((p_S)_*p_X^*\sigma\ne0\), so \((p_S)_*p_X^*\) is injective on the simple Hodge structure \(T\).
\end{proof}

\begin{lemma}\label{lem:surface-pg-one}
Let \(Z\) be a smooth projective surface with \(p_g(Z)=1\), and write \(Z_{\min}\) for its minimal model. If there is a nonzero morphism of Hodge structures \(T\to H^2(Z,\Q)\) or \(H^2(Z,\Q)\to T\), then
\[
 \dim T\le22-\rho(Z_{\min}).
\]
If \(\dim T=21\), then \(Z_{\min}\) is a K3 surface of Picard number one.
\end{lemma}

\begin{proof}
As in the proof of Lemma~\ref{lem:transcendental-cohomology}, \(T\) is simple and has no nonzero rational \((1,1)\)-classes. By semisimplicity \(T\) embeds in \(H^2(Z,\Q)\). As the exceptional curves are algebraic, \(T\) also injects into \(H^2(Z_{\min},\Q)/\NS(Z_{\min})_\Q\).
As \(p_g(Z_{\min})=1\), the canonical class of \(Z_{\min}\) is nef. By Noether's formula,
\[
 \dim T+\rho(Z_{\min})\le b_2(Z_{\min})
 =22-8q(Z_{\min})-K_{Z_{\min}}^2\le22 .
\]

If \(\dim T=21\), equality holds, since \(Z_{\min}\) is projective. Thus \(\rho(Z_{\min})=1\), \(q(Z_{\min})=0\) and \(K_{Z_{\min}}^2=0\). Picard number one implies that \(K_{Z_{\min}}\) is numerically trivial. An effective numerically trivial canonical divisor is zero, so \(Z_{\min}\) is a K3 surface.
\end{proof}

\begin{proposition}\label{prop:hyperplanes}
If every divisorial component of the discriminant is a hyperplane, then \(b_2(X)\le22\).
\end{proposition}

\begin{proof}
By \eqref{eq:budget}, \(\kappa_L>0\), so the discriminant has a divisorial component.

If all the hyperplanes contained a point \(p\), a general line \(L\) through \(p\) would avoid the remaining critical values, of codimension at least two. The period map on \(L\cap U\simeq\mathbb A^1\) would lift to a bounded realization of Siegel space and hence be constant. This contradicts maximal variation, since \(L\) meets the open set where the period map has injective differential.

Choose \(n-1\) discriminant hyperplanes with independent equations. Let \(F,\mathcal H,E\) be as in Lemma~\ref{lem:hyperplane-translation} and \(f_S:S\to F\) as in Lemma~\ref{lem:elliptic-trace}. Since \(\mathcal H\) is smooth, the N\'eron mapping property extends the quotient to \(\mathcal H\to\mathcal N(E)\) over \(F\). Its differential vanishes on \(N^*_{F/\PP^n}\) generically, hence everywhere. It induces a nonzero map
\[
 \Omega_F^1\longrightarrow\lambda^\vee,
 \qquad \lambda=(\operatorname{Lie}\mathcal N(E))^\vee.
\]
Since \(F\simeq\PP^1\), we have \(\deg\lambda\le2\). The smooth locus of \(f_S\) is the N\'eron model \cite[Example~3.13]{KimAut}, so \(K_S\) restricts to \(\omega_F\otimes\lambda\) on the zero section. Every effective canonical divisor is vertical since \(K_S\) is trivial on a general fibre. Restriction to the zero section is therefore injective on \(H^0(S,K_S)\), and Lemma~\ref{lem:elliptic-trace} gives
\[
 1\le p_g(S)\le h^0(F,\omega_F\otimes\lambda)\le1 .
\]

Any \((-1)\)-curve \(C\) would have \(K_S\cdot C=-1\) and hence be a component of an effective canonical divisor. In particular \(C\) would be vertical, contrary to relative minimality. The fibre and the section have independent classes in \(\NS(S)_\Q\), so Lemma~\ref{lem:surface-pg-one} gives \(\dim T\le20\) and \(b_2\le22\).
\end{proof}

\subsection{Monodromy and root systems}\label{sec:selection}

For a divisorial component of the discriminant, consider the closure in \(G\) of its tangent lines at smooth points. When this closure has codimension one, we call it the \emph{tangency divisor} of the component. The \emph{Chow divisor} of a stratum of codimension two in \(\PP^n\) is the closure in \(G\) of the lines meeting that stratum.

\begin{lemma}\label{prop:divisorial-boundary}
The divisorial components of the locus of nontransverse lines in \(G\) are
\begin{enumerate}
 \item the tangency divisors of the irreducible hypersurfaces \(D\subset\PP^n\setminus U\) with \(\deg D\ge2\), and
 \item the Chow divisors of the strata of codimension two in \(\PP^n\).
\end{enumerate}
A general line \(L\) in the tangency divisor of \(D\) has a unique point of tangency \(x\), with \((L\cdot D)_x=2\). The conormal line to the divisor at \(L\) determines \(x\).
\end{lemma}

\begin{proof}
The lines meeting a stratum of codimension at least three depend on at most \((n-3)+(n-1)=2n-4\) parameters. For lines contained in a hypersurface, counting two distinct points on the line gives the same bound \(2(n-1)-2\). Both loci have codimension at least two in \(G\).

Let \(D\) be a nonlinear divisorial component of the discriminant. At a general smooth point \(x\in D\) the second fundamental form is nonzero in characteristic zero. A general tangent line \(L\) at \(x\) therefore has \((L\cdot D)_x=2\). The pairs \((x,L)\) have dimension \((n-1)+(n-2)=\dim G-1\), and only finitely many such \(x\) lie on a general \(L\) in the image.

Write \(L=\PP(\widehat L)\) and let \(\widehat x\subset\widehat L\) represent \(x\). An equation \(\ell\) of the tangent hyperplane to \(D\) at \(x\) descends to \(\C^{n+1}/\widehat L\). A first-order deformation \(u\in T_LG=\Hom(\widehat L,\C^{n+1}/\widehat L)\) preserving tangency satisfies \((\ell\circ u)|_{\widehat x}=0\). Thus at a general \(L\) the conormal line to the tangency divisor is \(\widehat x\otimes\C\ell\). It determines \(x\), proving uniqueness.

For a general line meeting a codimension-two stratum at \(x\), the same calculation applies with \(\ell\) defining the hyperplane spanned by \(L\) and the tangent space to the stratum at \(x\). The point recovered from the conormal then varies in dimension \(n-2\), whereas for the tangency divisor of \(D\) it varies in dimension \(n-1\). Hence the two divisors are distinct.
\end{proof}

\begin{lemma}\label{lem:line-inertia}\samepage
Let \(D\) be a divisorial component of the discriminant with \(\deg D\ge2\), and let \(g\in H\) be the image of a meridian around its tangency divisor. For the fibre types in Lemma~\ref{lem:local-monodromy}, one has
\[
 \begin{array}{c|rrrr}
 \text{type} &\mathrm I&\mathrm {II}&\mathrm {III}&\mathrm {IV}\\ \hline
 \rk(g-1)&1&2&2&2\\
 \operatorname{ord}(g)&2&3&4&6
 \end{array}
\]
\end{lemma}

\begin{proof}
For a general line \(L_0\) in the tangency divisor and \(x\in L_0\cap U\), \(\Sigma_x\) meets the divisor transversely at \(L_0\) by the proof of Lemma~\ref{prop:divisorial-boundary}. Take the meridian in \(\Sigma_x\). On a nearby transverse line \(L\in\Sigma_x\), join \(x\) to the two punctures by arcs which agree outside a small ball about the point of contact. The corresponding meridians \(a,b\) have the same monodromy \(T_0\). For a parabolic cocycle \(c\), write \(u=c(a)\) and \(v=c(b)\), so that \(c(ab)=u+T_0v\). The half twist \((a,b)\mapsto(b,b^{-1}ab)\) fixes the other meridians and acts by
\[
 (u,v)\longmapsto(v,v+T_0^{-1}(u-v)).
\]

For \(z\in\im(T_0-1)\), let \(c_z\) take the values \(z,-T_0^{-1}z\) on \(a,b\), respectively, and zero on the other meridians. Since \(c_z(ab)=0\), these values define a parabolic cocycle. A coboundary takes equal values on \(a\) and \(b\), so \(z\mapsto[c_z]\) is injective by the invertibility of \(T_0+1\) (Lemma~\ref{lem:local-monodromy}).

Identifying \(W_L\) with \(W\), we obtain on \(H^1(L,j_*\V)=T\oplus W\)
\[
 (g-1)[c]=[c_{v-u}],\qquad g[c_z]=[c_{-T_0^{-1}z}] .
\]
Since \(-T_0^{-1}\) has no fixed vectors on \(\im(T_0-1)\), the classes \([c_z]\) form precisely \(\im(g-1)\). The image lies in \(W\) since \(g\) acts trivially on \(T\) and preserves \(W\). The ranks and orders follow from the action of \(-T_0^{-1}\) on \(\im(T_0-1)\) in types \(\mathrm I\)--\(\mathrm{IV}\).
\end{proof}

\begin{lemma}\label{lem:line-roots}
Suppose some \(g\in H\) satisfies one of the following conditions.
\begin{enumerate}
 \item \(g\) is a reflection.
 \item \(\rk(g-1)=2\) and \(\operatorname{ord}(g)\in\{3,4,6\}\).
\end{enumerate}
Then \(W\) is spanned by an \(H\)-invariant root system \(\Phi\). Its irreducible components are of ADE type, and \(H\) acts transitively on them.
\end{lemma}

\begin{proof}
In either case \(W\ne0\), so \(H\) acts irreducibly on \(W\) by Lemma~\ref{lem:radon-plane}. We use the lattice \(\Lambda\) of Lemma~\ref{lem:eval-lattice}. If \(g\) is a reflection, let \(\alpha\) generate \(\Lambda\cap\im(g-1)\), so the reflection in \(\alpha^\perp\) preserves \(\Lambda\).

In (2), replace \(g\) by \(g^2\) if its order is six. Let \(P=\im(g-1)\) and choose a shortest nonzero vector \(\alpha\in\Lambda_P=\Lambda\cap P\). The angle between \(\alpha\) and \(g\alpha\) has cosine \(c=-\tfrac12\) or \(0\) according as \(g|_P\) has order three or four. Every class in \(\Lambda_P/(\Z\alpha+\Z g\alpha)\) has a representative \(x\alpha+y g\alpha\) with \(|x|,|y|\le\tfrac12\). As
\[
 \|x\alpha+y g\alpha\|^2=(x^2+2cxy+y^2)\|\alpha\|^2
 \le\frac{1+|c|}{2}\|\alpha\|^2<\|\alpha\|^2,
\]
minimality of \(\|\alpha\|\) implies \(\Lambda_P=\Z\alpha+\Z g\alpha\).

For \(v\in\Lambda\), write \((g-1)v=a\alpha+b g\alpha\) with \(a,b\in\Z\). Pairing with \((g-1)\alpha\) gives
\[
 2(1-c)\langle v,\alpha\rangle=(b-a)(1-c)\|\alpha\|^2 .
\]
Thus \(s_\alpha(v)=v-(b-a)\alpha\in\Lambda\).

Let
\[
 \Phi=\{\beta\in\Lambda:\ \beta\text{ primitive},\
        \|\beta\|=\|\alpha\|,\ s_\beta(\Lambda)=\Lambda\}.
\]
Since \(\alpha\in\Phi\) and \(H\) acts irreducibly, the finite \(H\)-invariant set \(\Phi\) spans \(W\). For \(\beta,\gamma\in\Phi\), the vector \(s_\beta\gamma\) is primitive of the same length as \(\gamma\), and \(s_{s_\beta\gamma}=s_\beta s_\gamma s_\beta\) preserves \(\Lambda\). Hence \(s_\beta\gamma\in\Phi\). Moreover,
\[
 \frac{2\langle\gamma,\beta\rangle}{\langle\beta,\beta\rangle}\,\beta
 =\gamma-s_\beta\gamma\in\Lambda\cap\Q\beta=\Z\beta .
\]
Thus \(\Phi\) is crystallographic and, since all roots have the same length, reduced and simply laced. Its irreducible components are of ADE type. Each \(H\)-orbit of components spans \(W\) by irreducibility, so orthogonality of distinct components implies transitivity.
\end{proof}

\subsection{Evaluation maps of rank one}\label{sec:ranks}

\begin{proposition}\label{prop:curve-selection}
Suppose the discriminant has a divisorial component \(D\) of degree at least two. If for very general \(x\in U\) none of the images \(Z_s=e_s(D_x)\) is a curve, then all irreducible components of the root system \(\Phi\) of Lemma~\ref{lem:line-roots} have type \(\mathrm E_r\) for some \(n-1\le r\le8\).

In particular, if \(n\ge10\), there exists \(0\ne s\in\Lambda\) such that \(e_s(D_x)\) is a curve for general \(x\in U\).
\end{proposition}

\begin{proof}
By Lemma~\ref{lem:line-inertia}, the monodromy around the tangency divisor of \(D\) satisfies the hypotheses of Lemma~\ref{lem:line-roots}. Since \(\Lambda\) is countable, we may choose a very general \(x\in U\) such that \(\dim e_s(D_x)\) takes its generic value for every \(s\in\Lambda\). Suppose no \(Z_s\) is a curve. Then \(\dim Z_s\ge2\) for every \(s\ne0\) by Lemma~\ref{lem:eval-differential}.

Let \(U_i\) be the spans of the irreducible components of \(\Phi\). By Lemma~\ref{lem:line-roots}, \(H\) acts transitively on these components. Each joint evaluation has rank \(d_i\ge2\), so Proposition~\ref{cup:blocks} gives
\[
 d_i=m,\qquad r=\dim U_i\ge m=n-1.
\]
Normalize the roots to have squared length two. In type \(\mathrm D_r\) the dual of the root lattice is
\[
 \Z^r\ \cup\ \bigl((\tfrac12,\ldots,\tfrac12)+\Z^r\bigr).
\]
Since \(r\ge5\), the shortest vectors are \(\pm\varepsilon_j\), so \(H\) permutes the coordinate axes of all the components. Applying Proposition~\ref{cup:blocks} to the decomposition into these lines gives \(\dim Z_s=1\) for any nonzero \(s\in\Lambda\) on a coordinate axis, a contradiction.

In type \(\mathrm A_r\), write \(N=r+1\). In each component, for \(1\le j\le N\), let
\[
 s_j=\varepsilon_j-\frac1N\sum_{k=1}^N\varepsilon_k.
\]
The dual lattice is the image of \(\Z^N\) under orthogonal projection to the hyperplane of coordinate sum zero. For \(u\in\Z^N\) with nonconstant coordinates,
\[
 \left\|\sum_j u_js_j\right\|^2
 =\frac1N\sum_{j<k}(u_j-u_k)^2\ge\frac{N-1}{N}.
\]
Equality holds precisely when all but one of the coordinates agree and the remaining one differs by \(1\) or \(-1\). Thus the shortest vectors are \(\pm s_j\). The only relation up to scalars among the \(s_j\) is \(\sum_j s_j=0\), so \(H\) permutes the vectors \(s_j\) up to a common sign on each component.

In the proof of Proposition~\ref{cup:blocks}, take \(q_i=\sum_j s_j^2\). Since \(H\) permutes the \(q_i\) and \(d_i=m\), we have \(\Theta_i a_w=\lambda h a_w\) for \(w\in U_i\), with \(\lambda>0\). By linearity in \(q_i\), \(\Theta_i=\sum_j\eta_{s_j}\) and the sum in~\eqref{cup:positive} may be taken over all \(N\) vectors \(s_j\) with unit coefficients.

For \(a,b,c\in V\), write \(a_j=a_{s_j}\), \(b_j=b_{s_j}\), \(c_j=c_{s_j}\) and \(\eta_j=\eta_{s_j}\) within each component. The assignments
\[
 s_j\longmapsto a_j b_j c_j-\frac1N\sum_k a_k b_k c_k,\qquad
 s_j\longmapsto \eta_j a_j-\frac1N\sum_k\eta_k a_k
\]
respect the relation and change sign under simultaneous negation of the \(s_j\). Extending over all components gives morphisms \(\V^{\otimes3}\to\mathcal M\) and \(\V(-1)\to\mathcal M\), respectively.

For holomorphic \(a,b,c\), the first assignment vanishes by Lemma~\ref{lem:cup-products}(2). Thus on each component there is a holomorphic three-form \(\tau\) such that for every \(j\),
\[
 \tau=a_j b_j c_j,\qquad \tau\wedge a_j=0.
\]
For fixed \(a\ne0\), the \(a_j\) span the cotangent space at a general point by \eqref{cup:positive}. Since \(m>3\), we have \(\tau=0\). Varying \(a,b,c\) gives \(\dim Z_{d s_j}\le2\) for any positive integer \(d\) with \(d s_j\in\Lambda\). Equality holds by assumption.

By Lemma~\ref{lem:cup-products}(1) the second assignment gives a scalar \(\mu\in\Q\) such that
\[
 B_i(a)=(\eta_j-\mu h)a_j=\frac1N\sum_k\eta_k a_k
\]
is independent of \(j\). For holomorphic \(a\ne0\), we have \(B_i(a)a_j=0\) for each \(j\). Multiplying by \(\mathrm i\bar a_j\) and summing gives, by \eqref{cup:positive},
\[
 0=\Theta_i B_i(a)=\lambda h B_i(a),
\]
where the last equality uses \(\Theta_i a_j=\lambda h a_j\). Since \(\lambda>0\), conjugation and linearity give \(hB_i(a)=0\) for all \(a\in V_\C\).

Writing \(\theta\) as a sum of products \(ab\) and using \(h(\eta_j-\mu h)a_j=0\), we obtain \(h\eta_j^2=\mu h^2\eta_j\). Since \(\dim Z_{d s_j}=2\), we have \(\eta_j^3=0\) and
\[
 0<\int_{R_x}\eta_j^2h^{m-2}=\mu\int_{R_x}\eta_j h^{m-1}.
\]
In particular \(\mu>0\), whereas
\[
 0=\int_{R_x}\eta_j^3h^{m-3}=\mu\int_{R_x}\eta_j^2h^{m-2}.
\]
This excludes \(\mathrm A_r\). By Lemma~\ref{lem:line-roots}, each component must therefore have type \(\mathrm E_r\) with \(n-1\le r\le8\), which is impossible for \(n\ge10\).
\end{proof}

\section{The Surface Cover}\label{sec:reconstruction}
\subsection{Tangent directions}

In this section fix \(0\ne s\in\Lambda\) such that \(Z_s=e_s(D_x)\) is a curve for general \(x\in U\). Then \(W\ne0\), so \(H\) acts absolutely irreducibly on \(W\) by Lemma~\ref{lem:radon-plane}. Let \(G_s\) be the normalization of \(G\) in the cover with fibre \(Hs\). Write \(P_y\subset \PP^n\) for the hyperplane corresponding to \(y\in (\PP^n)^\vee\).

For a linear subspace \(M\subset \PP^n\), write \(M^\perp=\{y\in (\PP^n)^\vee:M\subset P_y\}\). The symplectic form identifies \(\PP(T_0A_x)\) with \(\PP(T_x^*\PP^n)\simeq x^\perp\).

\begin{proposition}\label{prop:surface}
There is a dominant rational map \(\psi:G_s\dashrightarrow Y\) to a nondegenerate surface \(Y\subset (\PP^n)^\vee\) with \(\deg Y\ge n-1\). If \(a\) lies over \(L\) and \(\psi(a)\) is defined, then \(L\subset P_{\psi(a)}\). For general \(x\in \PP^n\), the restriction over \(\Sigma_x\) is
\[
 \bigl(\PP(T^*_{Z_s}A_x)\bigr)^\nu\dashrightarrow Z_s^\nu
 \xrightarrow{\ z\mapsto T_z Z_s\ }Y\cap x^\perp ,
\]
under Proposition~\ref{prop:evaluation}, where we identify \(T_zA_x\) with \(T_0A_x\) by translation.
\end{proposition}

\begin{proof}
By Lemma~\ref{lem:eval-differential}, all evaluations are defined over a common dense open subset of \(U\). After shrinking this open subset, we may assume that \(e_t(D_x)\) is a curve for each \(t\in Hs\) and that the values of these maps on a general marked line through \(x\) are pairwise distinct. Since taking \(H_s\)-invariants commutes with base change, \(G_s|_{\Sigma_x}=D_x/H_s\). Thus Proposition~\ref{prop:evaluation} and its proof apply also at the geometric generic point.

The two-form \(\tau\) constructed in the proof of Lemma~\ref{lem:eval-differential} comes from the base of the universal line and is \(H_s\)-invariant, so it descends to a smooth model of \(G_s\).

For general \(L\in G\) and general \(x\in L\cap U\), use the notation of the proof of Lemma~\ref{prop:divisorial-boundary}. At a point unramified over \(L\), we have
\[
 T_LG=\Hom(\widehat L,\C^{n+1}/\widehat L),\qquad
 T_L\Sigma_x=\Hom(\widehat L/\widehat x,\C^{n+1}/\widehat L).
\]
As \(L\) varies through \(x\), the multisection and its translate take values at \(x\) in the Lagrangian fibre \(X_x\). Thus \(\tau\) vanishes on \(T_L\Sigma_x\) for general \(x\in L\), hence for all \(x\in L\) by closedness. In a basis of \(\widehat L\) whose first vector spans \(\widehat x\), the matrix of \(\tau\) has the form
\[
 \begin{pmatrix}0&M_s\\-M_s^{\mathsf t}&0\end{pmatrix},
 \qquad M_s=M_s^{\mathsf t}.
\]
A change of basis of \(\widehat L\) multiplies \(M_s\) by a nonzero scalar.

In local cotangent coordinates \((x_i,z_i)\), translation by \(s\) takes \(z_i\) to \(z_i+u_i\). For \(v\in T_L\Sigma_x\) and \(w\) tangent to the incidence, the difference of the pullbacks is \(\sum_i du_i(v)\,dx_i(w)\), independent of the branch of the multisection. By \eqref{eq:evaluation}, the second variable factors through \(T_x\PP^n/T_xL=\Hom(\widehat x,\C^{n+1}/\widehat L)\).

Thus \(\ker M_s\) identifies with the kernel of the evaluation differential on \(T_L\Sigma_x\), and \(\rk M_s=\dim Z_s=1\) at a general point. The inverse image of \(\ker M_s\) in \(\C^{n+1}\) defines a hyperplane containing \(L\), hence a rational map \(\psi:G_s\dashrightarrow(\PP^n)^\vee\). Let \(Y\) be the closure of its image.

By Proposition~\ref{prop:evaluation}, the restriction over \(\Sigma_x\) is the tangent-line map in the statement, constant on each conormal fibre. For distinct general \(x,x'\in L\), we have \(T_L\Sigma_x\cap T_L\Sigma_{x'}=0\) since \(\widehat x\) and \(\widehat x'\) span \(\widehat L\). The tangent spaces to the two conormal fibres are therefore \((n-2)\)-dimensional subspaces of \(\ker d\psi\) with trivial intersection. Hence
\[
 \dim Y\le (2n-2)-2(n-2)=2.
\]

For very general \(x\), \(Z_s\) generates the simple abelian variety \(A_x\), so no nonzero invariant one-form vanishes on \(TZ_s\). The image of the tangent map \(Z_s^\nu\to x^\perp\) therefore spans \(x^\perp\). As \(x\) varies, it follows that \(Y\) is a nondegenerate surface. By Bertini, \(Y\cap x^\perp\) is irreducible for general \(x\), hence equal to this image. On the normalization \(C\) of \(Y\cap x^\perp\) we therefore have \(n\le h^0(C,\mathcal O_C(1))\le\deg Y+1\).
\end{proof}

Let \(J_Y=\{(y,L):y\in Y,\ L\subset P_y\}\).

\begin{proposition}\label{prop:reconstruction}
There is a finite cover \(\phi:S_0\to Y\) and a birational map over \(J_Y\)
\begin{equation}\label{eq:reconstruction}
 G_s\dashrightarrow J_Y\times_Y S_0
 =\{(z,L):z\in S_0,\ L\subset P_{\phi(z)}\}.
\end{equation}
For a general plane \(P\subset \PP^n\), the restriction \(G_s|_{P^\vee}\) is birational to \(S_0\). For a general \(x\in \PP^n\), \(G_s|_{\Sigma_x}\) is birational to a \(\PP^{n-2}\)-bundle over \(\phi^{-1}(Y\cap x^\perp)\).
\end{proposition}

\begin{proof}
The composite \(G_s\dashrightarrow J_Y\to G\) is dominant and \(\dim J_Y=\dim G\), so \(G_s\dashrightarrow J_Y\) is dominant and generically finite. Let \(\widehat J_Y\) be the normalization of \(J_Y\) in \(\C(G_s)\). The universal lines over \(\widehat J_Y\) and \(G_s\) are birational by a map preserving \((x,y,L)\), where \(x\in L\subset P_y\).

Let \((x,y)\) be a geometric generic point of the incidence
\[
 R=\{(x,y)\in \PP^n\times Y:x\in P_y\}.
\]
Write
\[
 G_y=\{L\in G:L\subset P_y\}\simeq\Gr(2,n),\qquad
 \Sigma_{x,y}=G_y\cap\Sigma_x\simeq\PP^{n-2}.
\]
The fibre of the universal line over \(\widehat J_Y\) at \((x,y)\) is finite over \(\Sigma_{x,y}\).

First take the geometric generic fibre over \(\PP^n\). By Proposition~\ref{prop:surface}, the fibre of the universal line over \(G_s\) at \(x\) is the normalized projectivized conormal variety of \(Z_s\). The tangent map
\[
 Z_s^\nu\longrightarrow Y\cap x^\perp
\]
is nonconstant, hence finite. For a geometric generic point \(y\) of \(Y\cap x^\perp\), every preimage of \(y\) lies over a smooth point of \(Z_s\). Its conormal fibre maps isomorphically to \(\Sigma_{x,y}\).

Over \(x\) the two universal lines agree on dense open sets with complements of dimension at most \(n-2\). On the normalized projectivized conormal variety the map to \(Y\cap x^\perp\) extends by composition with the projection to \(Z_s^\nu\). The complements therefore have dimension at most \(n-3\) over \(y\). By the fibre dimension theorem, every component of the geometric generic fibre over \((x,y)\) has dimension \((2n-1)-(n+1)=n-2\). Thus each maps with degree one to \(\Sigma_{x,y}\).

Now consider the geometric generic fibre of \(\widehat J_Y\to Y\) over \(\overline{\C(Y)}\subset\overline{\C(R)}\). Each component \(F\) is normal in characteristic zero and maps finitely and surjectively to \(G_y\). Since \(x\) is a geometric generic point of \(P_y\), Lemma~\ref{lem:lines-through-point} and its proof show that \(F\times_{G_y}\Sigma_{x,y}\) is integral. It is therefore a component of the fibre over \((x,y)\) considered above. Since \(\Sigma_{x,y}\) meets the open set over which \(F\to G_y\) is \'etale, restriction preserves the degree. Thus
\[
 \deg(F\to G_y)=\deg(F\times_{G_y}\Sigma_{x,y}\to\Sigma_{x,y})=1.
\]

Let \(S_0\) be the normalization of \(Y\) in the relative algebraic closure of \(\C(Y)\) in \(\C(G_s)\). In characteristic zero the generic fibre over \(S_0\) is geometrically integral. Its degree over the Grassmannian of lines in \(P_y\) is one after extension to \(\overline{\C(Y)}\). Hence \(\C(G_s)=\C(S_0)\C(J_Y)\), proving \eqref{eq:reconstruction}.

For fixed \(y\), the condition \(P\subset P_y\) has codimension three. Since \(\dim Y=2\), a general \(P\) gives an inverse \(y\mapsto(y,P\cap P_y)\) to \(J_Y|_{P^\vee}\to Y\). The incidence of lines in planes shows that \eqref{eq:reconstruction} restricts birationally over a general \(P^\vee\).

The analogous incidence of points and lines gives the restriction over a general \(\Sigma_x\), with fibre the lines through \(x\) in \(P_{\phi(z)}\) for \(z\in\phi^{-1}(Y\cap x^\perp)\). If \(\deg\phi=2\), the involution of \(S_0\) induces that of \(G_s\) over \(J_Y\) by \eqref{eq:reconstruction}.
\end{proof}

\subsection{Cohomology of the cover}

Write \(\ell=\deg Y\) and \(e=\deg\phi\). A marking of a general line \(L\) identifies the fibre of \(G_s\to G\) over \(L\) with \(Hs\). The fibres of the resulting map \(Hs\xrightarrow{\psi}Y\cap L^\perp\) form \(\ell\) blocks \(B_1,\ldots,B_\ell\) of size \(e\).

\begin{lemma}\label{lem:contact-pairs}
In a general fibre of the conormal Gauss map of \(Z_s\), monodromy acts transitively on the ordered pairs of points in distinct blocks.
\end{lemma}

\begin{proof}
By Propositions~\ref{prop:surface} and~\ref{prop:reconstruction}, two points lie in distinct blocks precisely when their translated tangent lines are distinct. Let \(U_2\subset Z_{s,\mathrm{reg}}^2\) be the open set of pairs with distinct translated tangent lines. The incidence
\[
 \{(p,q,[\xi])\in U_2\times\Sigma_x:
       \xi|_{T_p Z_s+T_q Z_s}=0\}
\]
is a \(\PP^{n-3}\)-bundle over \(U_2\), hence irreducible. Over a dense open subset of \(\Sigma_x\) it is the finite \'etale cover of ordered pairs in distinct blocks, proving transitivity.
\end{proof}

\begin{proposition}\label{prop:block-spans}
\begin{enumerate}
\item If \(e=1\), then \(\Q[Hs]\simeq\Q\oplus W\) as \(H\)-modules. For a smooth projective model \(S\) of \(Y\), we have \(p_g(S)=1\) and an inclusion of Hodge structures \(T\hookrightarrow H^2(S,\Q)\).
\item If \(e>1\), the subspaces \(W_i=\langle B_i\rangle_\Q\) have equal dimension and give
\[
 W=\bigoplus_{i=1}^{\ell} W_i,\qquad W_i\perp W_j\ (i\ne j),
 \qquad k=\ell\dim W_1.
\]
\item If \(e>1\) and \(\dim W_i=1\), then \(e=2\) and \(\ell=k\).
\end{enumerate}
\end{proposition}

\begin{proof}
By Lemma~\ref{lem:contact-pairs}, the inner product of two elements of \(Hs\) from distinct blocks is independent of the pair.

Suppose \(e=1\). The vectors \(s_1,\ldots,s_\ell\) of \(Hs\) span \(W\) and sum to zero since \(W^H=0\). Thus \(\langle s_i,s_j\rangle=-\|s\|^2/(\ell-1)\) for \(i\ne j\). Their Gram matrix has rank \(\ell-1\), so \(\Q[Hs]\simeq\Q\oplus W\).

For a general plane \(P\subset\PP^n\), let \(Z\) be the normalization of \(G_s|_{P^\vee}\). The finite map \(Z\to P^\vee\) is small, and the local system on general lines in \(P\) is \(\Q\oplus\W(1)\). Hence by \eqref{eq:planar},
\[
 \IH^2(Z,\Q)\simeq H^2(P^\vee,\Q)\oplus T .
\]
Since \(Z\) is birational to \(S\) and resolving a normal surface adds only divisor classes in degree two, \(T\) embeds in \(H^2(S,\Q)\) and \(p_g(S)=1\).

For \(e>1\), let \(W'_i\) be the span of the differences \(t-u\) for \(t,u\in B_i\). Then \(W_i\perp W'_j\) for \(i\ne j\). Since \(\sum_iW'_i\) is nonzero and \(H\)-invariant, irreducibility gives \(W=\bigoplus_i W'_i\), an orthogonal sum. Thus
\[
 W'_i\subseteq W_i\subseteq\Bigl(\bigoplus_{j\ne i}W'_j\Bigr)^\perp=W'_i .
\]
The subspaces \(W_i\) have the same dimension by transitivity on the blocks.

If \(\dim W_i=1\), the elements of \(B_i\) have equal norm and lie on a line, so \(B_i=\{t,-t\}\) for some \(t\). Thus \(e=2\) and \(\ell=k\).
\end{proof}

For \(e>1\), let \(S_{\mathrm{Gal}}\) be the normalization of \(Y\) in the Galois closure of \(\C(S_0)/\C(Y)\), with Galois group \(K\). Let \(\widetilde S\) be an equivariant resolution of \(S_{\mathrm{Gal}}\).

\begin{lemma}\label{lem:block-cohomology}
\(\operatorname{Stab}_H(B_i)\) acts on \(W_i\) through its quotient \(K\). The \(K\)-module \(W_i\) is faithful and absolutely irreducible. There is an inclusion of Hodge structures
\begin{equation}\label{eq:blocks}
 T\hookrightarrow\Hom_K(W_i(1),H^2(\widetilde S,\Q)),
 \qquad
 \dim\Hom_K(W_{i,\C},H^{2,0}(\widetilde S))=1.
\end{equation}
\end{lemma}

\begin{proof}
By \eqref{eq:reconstruction} and the pure transcendence of \(\C(J_Y)/\C(Y)\), the Galois closure over \(J_Y\) is the base change of \(S_{\mathrm{Gal}}\to Y\). The block stabilizer therefore maps onto \(K\), with the same kernel on the block and on its span.

If \(W_{i,\C}\) had a proper nonzero \(K\)-invariant subspace, its translates in the direct sum of Proposition~\ref{prop:block-spans} would give a proper nonzero \(H\)-invariant subspace of \(W_\C\).

Let \(H_i\) be the stabilizer of the block \(B_i\). Proposition~\ref{prop:block-spans} gives
\[
 W(1)=\bigoplus_{hH_i\in H/H_i}hW_i(1)\simeq\operatorname{Ind}_{H_i}^H W_i(1).
\]
The projection \(Y\to P^\vee\), \(y\mapsto P\cap P_y\), is finite for general \(P\), since the pullback of \(\mathcal O_{P^\vee}(1)\) is ample. Write \(\pi:S_{\mathrm{Gal}}\to Y\). Over a dense open subset of \(P^\vee\), the self-duality of \(W_i(1)\) identifies \(\W(1)\) with the pushforward of \(\Hom_K(W_i(1),\pi_*\Q)\) under \(Y\to P^\vee\). Finite pushforward commutes with intermediate extension, so \eqref{eq:planar} gives
\[
 T\simeq\Hom_K(W_i(1),\IH^2(S_{\mathrm{Gal}},\Q)).
\]
An equivariant resolution adds only classes of type \((1,1)\) in degree two, giving \eqref{eq:blocks}.
\end{proof}

\begin{lemma}\label{lem:cover-curves}
For \(e>1\), let \(E=W_i(1)\) with its \(K\)-action. For \(e=1\), take \(K=1\), \(E=\Q\) and let \(\widetilde S\) be a resolution of \(Y\). Over a dense open subset of \(U\), the pullbacks \(C_x\subset\widetilde S\) of \(Y\cap x^\perp\) form a family of smooth curves.
\begin{enumerate}
\item On this open set there is an isomorphism of variations
\[
 \Hom_K(E,H^1(C_x,\Q))\simeq\IH^1(\Sigma_x,\W(1)).
\]
The fixed part on the left is \(\Hom_K(E,H^1(\widetilde S,\Q))\) via restriction.
\item Evaluation induces a morphism from the family of curves \(C_x\) to \(A\).
\end{enumerate}
\end{lemma}

\begin{proof}
By Bertini, \(C_x\) is smooth and connected. A general \(x^\perp\) avoids the images of the exceptional curves of \(\widetilde S\) over the finite cover of \(Y\), so \(C_x\to Y\cap x^\perp\) is finite.

Let \(I_x\to C_x\) be the \(\PP^{n-2}\)-bundle whose fibre at \(z\) consists of the lines through \(x\) in \(P_y\), where \(y\) is the image of \(z\) in \(Y\). Since \(Y\cap x^\perp\) spans \(x^\perp\) by Proposition~\ref{prop:surface}, every \(L^\perp\) for \(L\in\Sigma_x\) meets this curve in finitely many points. Thus the projection \(p:I_x\to\Sigma_x\) is finite.

On the common \'etale open in \(\Sigma_x\), base change as in Lemma~\ref{lem:block-cohomology} gives \(\Hom_K(E,p_*\Q)\simeq\W(1)\) if \(e>1\). If \(e=1\), then \(p_*\Q\simeq\Q\oplus\W(1)\). Since finite pushforward commutes with intermediate extension and \(H^1(\Sigma_x,\Q)=0\), we have
\[
 \Hom_K(E,H^1(C_x,\Q))\simeq
 \Hom_K(E,H^1(I_x,\Q))\simeq\IH^1(\Sigma_x,\W(1)).
\]
The incidences and the maps are defined over a dense open subset of \(\PP^n\).

The incidence of all hyperplane sections is a smooth projective bundle over \(\widetilde S\), so the global invariant cycle theorem \cite[Theorem~33]{CharlesSchnell} identifies the fixed part with the image of restriction. For any nonzero holomorphic one-form \(\alpha\) on \(\widetilde S\),
\[
 \int_{C_x}i\alpha|_{C_x}\wedge\overline{\alpha|_{C_x}}
 =\int_{\widetilde S}i\alpha\wedge\bar\alpha\wedge [C_x]>0,
\]
since the pullback of the hyperplane form is positive where \(\widetilde S\to Y\) has rank two. Hence restriction is injective.

By Proposition~\ref{prop:reconstruction}, the projection \(\widetilde S\to S_0\) pulls evaluation back to a rational map \(I_x\dashrightarrow A_x\). It factors through \(C_x\), since every rational map \(\PP^{n-2}\dashrightarrow A_x\) is constant. Properness of \(A\to U\) extends the map on the smooth generic curve to a morphism, which spreads out after shrinking \(U\).
\end{proof}

\subsection{Covers of cones}\label{sec:ruling}

\begin{lemma}\label{lem:cone}
If \(e>1\) and \(\dim W_i\ge2\), then \(Y\subset (\PP^n)^\vee\) is a cone over a nondegenerate curve \(B_0\subset\PP^{n-1}\).
\end{lemma}

\begin{proof}
Suppose \(Y^\vee\) is a hypersurface. Biduality and generic smoothness give a nondegenerate second fundamental form at the general point of contact. A general hyperplane through this point meets the tangent hyperplane section there with multiplicity two. Thus two points of \(Y\cap L^\perp\) coalesce along the tangency divisor of \(Y^\vee\), and inertia exchanges their blocks.

The first factor of the conormal to this divisor recovers the point of tangency, which ranges over a dense open subset of \(Y^\vee\). Since inertia is nontrivial, Lemma~\ref{prop:divisorial-boundary} identifies \(Y^\vee\) with a discriminant component.

Let \(g\in H\) be the image of the meridian and \(W_i,W_j\) the two summands it exchanges. Projection to \(W_i\) embeds \((W_i\oplus W_j)^g\) in \(W_i\), so Lemma~\ref{lem:line-inertia} gives
\[
 2\ge\rk(g-1)\ge 2\dim W_i-\dim(W_i\oplus W_j)^g\ge\dim W_i\ge2 .
\]
Thus \(g\) fixes the other summands pointwise, and every \(w\in W_i\) is the first component of a fixed vector \(w+gw\). Hence \(g^2=1\), contrary to the list of orders for \(\rk(g-1)=2\).

It follows that \(\operatorname{codim}Y^\vee\ge2\). By biduality the general contact locus is linear and positive-dimensional, hence a line since \(Y\) is a nondegenerate surface.

Only finitely many lines on \(Y\) pass through a general smooth point \(y\), for otherwise \(Y\) would contain its tangent plane at \(y\). The hyperplanes containing this plane form an irreducible family, so a general member has the same contact line through \(y\). At a general point of this line the tangent plane lies in every hyperplane of the family and therefore equals the tangent plane at \(y\). The differential of the nonconstant Gauss map thus has a one-dimensional kernel at a general point, which determines the ruling through that point.

Parametrize the contact lines \(\PP(E_t)\) by a smooth projective curve \(\Gamma\). Constancy of the tangent plane along a ruling gives \(\rk(\dot E_t:E_t\to(\C^{n+1})^\vee/E_t)=1\) for general \(t\). If \(\ker\dot E_t\) is independent of \(t\), then \(Y\) is a cone. Otherwise choose a local generator \(c(t)\) of \(\ker\dot E_t\). Then \(c'(t)\in E_t\), and for general \(t\)
\[
 E_t=\langle c(t),c'(t)\rangle,\qquad c''(t)\notin E_t.
\]
Let \(C_0\subset (\PP^n)^\vee\) be the closure of the image of \(t\mapsto[c(t)]\). For general \(t\), the ruling \(\PP(E_t)\) is the tangent line to \(C_0\) at \([c(t)]\). Thus the linear span of \(C_0\) contains \(Y\) and equals \((\PP^n)^\vee\).

A general codimension-two subspace through \([c(0)]\) can be defined by linear forms \(u,v\) with
\[
 u(c(t))=t+O(t^2),\qquad v(c(t))=\alpha t^2+O(t^3),
 \quad \alpha\ne0.
\]
Choose a linear form \(w\) with \(w(c(0))=1\). The ruling \(\PP(E_t)\) meets \(\{u=v+\epsilon w=0\}\) precisely at the zeros of
\[
 \begin{vmatrix}
 u(c(t)) & u(c'(t))\\
 (v+\epsilon w)(c(t)) & (v+\epsilon w)(c'(t))
 \end{vmatrix}
 =\alpha t^2-\epsilon+O(t^3)+\epsilon O(t) .
\]
Thus the cover parametrizing the blocks has simple ramification along the Chow divisor of \(C_0\).

This Chow divisor is the tangency divisor of \(C_0^\vee\). Indeed, a general line \(L\) in it lies in \(P_y\) for the unique \(y\in C_0\cap L^\perp\). The point of \(L\) annihilating the tangent line at \(y\) is a smooth point of \(C_0^\vee\) with tangent hyperplane \(P_y\).

By Lemma~\ref{prop:divisorial-boundary}, \(C_0^\vee\) is a discriminant component. The image \(g\) of a meridian exchanges two blocks, so the same argument gives \(\rk(g-1)=2\) and \(g^2=1\), a contradiction. Thus \(Y\) is a cone over a curve \(B_0\), which is nondegenerate since \(Y\) is.
\end{proof}

\begin{proposition}\label{prop:no-cone-blocks}
If \(n\ge6\) and \(e>1\), the spaces \(W_i\) in Proposition~\ref{prop:block-spans} have dimension one.
\end{proposition}

\begin{proof}
Suppose \(\dim W_i\ge2\) and write \(E=W_i(1)\). By Lemma~\ref{lem:cover-curves}(1) and Proposition~\ref{prop:star}, the fixed part of \(\Hom_K(E,H^1(C_x,\Q))\) comes from \(\widetilde S\) and the nonconstant part has dimension at most \(\rk\V=2n\). Hence for general \(x\),
\[
 \dim\Hom_K(E,H^1(C_x,\Q))
 \le 2n+\dim\Hom_K(E,H^1(\widetilde S,\Q)).
\]

By Lemma~\ref{lem:cone}, \(Y\) is a cone. Let \(\Gamma\) be the normalization of a hyperplane section avoiding the vertex. The rulings form a \(\PP^1\)-bundle over \(\Gamma\) birational to \(Y\). After equivariant blowups, the ruling map \(p:\widetilde S\to\Gamma\) is a morphism. For general \(t\in\Gamma\), the fibre \(F=p^{-1}(t)\) is a smooth, possibly disconnected cover of the corresponding ruling. Write \(2a=\dim\Hom_K(E,H^1(F,\Q))\).

By Lemma~\ref{lem:block-cohomology} and adjunction, the \(K\)-equivariant composite
\[
 E_\C\longrightarrow H^0(\widetilde S,K_{\widetilde S})
 \longrightarrow K_\Gamma|_t\otimes H^0(F,K_F)
\]
is nonzero for general \(t\). Since \(K\) acts trivially on \(K_\Gamma|_t\), the representation \(E_\C\) occurs in \(H^{1,0}(F)\) and, by complex conjugation, in \(H^{0,1}(F)\). Thus \(a\ge1\).

Normalize the ruled surface in \(\C(S_{\mathrm{Gal}})\). Remove the branch locus and omit finitely many rulings so that the punctured rulings form a locally trivial family. The Galois cover remains connected over this open set. By the homotopy exact sequence, the image \(K_0\subseteq K\) of the fundamental group of a punctured ruling is normal.

If \(K_0=1\), then \(F\) is a disjoint union of copies of \(\PP^1\), contrary to \(a\ge1\). Since \(E\) is faithful and irreducible, \(E^{K_0}=0\). The components of \(F\) form the \(K\)-set \(K/K_0\), so \(\Hom_K(E,H^j(F,\Q))=0\) for \(j=0,2\).

Let \(\Gamma^\circ\subset\Gamma\) be the open set over which \(p\) is smooth. Restriction to \(p^{-1}(\Gamma^\circ)\) is injective in degree one since loops can avoid the deleted fibres. As \(\Hom_K(E,R^0p_*\Q)=0\) over \(\Gamma^\circ\), the Leray spectral sequence and evaluation at \(t\) give
\[
 \Hom_K(E,H^1(\widetilde S,\Q))\hookrightarrow\Hom_K(E,H^1(F,\Q)).
\]
Thus \(\dim\Hom_K(E,H^1(C_x,\Q))\le 2n+2a\).

For the cover \(\pi_F:F\to\PP^1\) of a general ruling, the sheaf \(\Hom_K(E,(\pi_F)_*\Q)\) has generic rank \(\dim E\) and Euler characteristic \(-2a\). At \(z\in\PP^1\) its stalk has dimension \(\dim E^{g_z}\), where \(g_z\) generates inertia. Hence
\[
 \sum_{z\in\PP^1}\rk((g_z-1)|_E)=2a+2\dim E .
\]
Let \(D_j\) run over the branch curves dominating \(\Gamma\) other than the section contracted to the vertex. Write \(m_j=\deg(D_j\to\Gamma)\) and \(c_j=\rk((g_z-1)|_E)\) for \(z\) a general point of \(D_j\). Since the point of the ruling over the vertex contributes at most \(\dim E\), we have \(\sum_j m_jc_j\ge2a+\dim E\).

A general hyperplane through the vertex pulls back to the contracted section and \(\ell=\deg Y\) rulings. These rulings meet \(D_j\) in \(m_j\ell\) distinct points off the section, so \(\deg D_j\ge m_j\ell\) with respect to the pullback of \(\mathcal O_Y(1)\). A general hyperplane avoiding the vertex cuts out a curve with normalization \(\Gamma\) and meets \(D_j\) transversely in \(\deg D_j\) points. Applying the same Euler characteristic formula to \(C_x\to\Gamma\) and counting only these points, we obtain
\[
 \begin{aligned}
 2n+2a&\ge\dim\Hom_K(E,H^1(C_x,\Q))\\
      &\ge (2g(\Gamma)-2)\dim E+\sum_j c_j\deg D_j\\
      &\ge (2g(\Gamma)-2)\dim E+(2a+\dim E)\ell .
 \end{aligned}
\]
By Proposition~\ref{prop:surface}, \(\ell\ge n-1\). Since \(a\ge1\), \(\dim E\ge2\) and \(n\ge6\), it follows that
\[
 2n\ge(2n-4)a+(n-3)\dim E\ge4n-10>2n,
\]
a contradiction.
\end{proof}

\subsection{Jacobians and Prym varieties}

Let \(\eta\) be the generic point of \(\PP^n\). On a projective resolution \(S\to S_0\), let \(C_\eta\) be the pullback of the generic hyperplane section of \(Y\).

If \(e=2\), resolve equivariantly and blow up the isolated fixed points of the involution \(\iota\) so that \(Y_0=S/\iota\) is smooth. Write \(D_\eta=C_\eta/\iota\) and \(u=\dim H^{1,0}(S)^-\), where \(-\) denotes the anti-invariant part. Let \(J_0\) be the image of \((1-\iota)\operatorname{Pic}^0(S)_\eta\) under restriction to \(C_\eta\). We write \(\operatorname{Prym}(C_\eta/D_\eta)=(1-\iota)\operatorname{Pic}^0(C_\eta)\).

\begin{theorem}\label{thm:surface-cover}
The cover \(\phi:S_0\to Y\) has degree \(e=1\) or \(2\).\samepage
\begin{enumerate}
\item If \(e=1\), then \(T\hookrightarrow H^2(S,\Q)\) and \(b_2\le23\). If equality holds, the minimal model of \(S\) is a K3 surface of Picard number one, \(g(C_\eta)=n\), and evaluation induces an isogeny \(\operatorname{Pic}^0(C_\eta)\to A_\eta\) over \(\eta\).
\item If \(e=2\), then \(\dim H^{2,0}(S)^-=1\) and there are inclusions of Hodge structures
\[
 T\hookrightarrow H^2(S,\Q)^-,\qquad
 H^1(S,\Q)^-\hookrightarrow H^3(X,\Q)(1).
\]
One has \(g(C_\eta)-g(D_\eta)=n+u\) and \(\dim J_0=u\). Evaluation induces an isogeny over \(\eta\)
\[
 \operatorname{Prym}(C_\eta/D_\eta)/J_0\longrightarrow A_\eta .
\]
\end{enumerate}
\end{theorem}

\begin{proof}
If \(e>1\), then \(\dim W_i=1\) by Proposition~\ref{prop:no-cone-blocks}, and hence \(e=2\) by Proposition~\ref{prop:block-spans}(3).

If \(e=1\), Proposition~\ref{prop:block-spans}(1) gives \(p_g(S)=1\) and \(T\hookrightarrow H^2(S,\Q)\), so \(b_2-2=\dim T\le21\) by Lemma~\ref{lem:surface-pg-one}. To prove the remaining assertions in~(1), assume \(b_2=23\). By the same lemma the minimal model is a K3 surface of Picard number one, so \(H^1(S,\Q)=0\).

For \(e=2\), each block is \(\{t,-t\}\). The action on its span is the sign representation, so Lemma~\ref{lem:block-cohomology} gives \(T\hookrightarrow H^2(S,\Q)^-\) and \(\dim H^{2,0}(S)^-=1\). By \eqref{eq:reconstruction}, \(\iota\) exchanges \(t\) and \(-t\) on the general fibre over \(J_Y\). Since \(e_{-t}=-e_t\), evaluation on \(C_x\) changes sign under \(\iota\).

In both cases the field extension \(\C(S_0)/\C(Y)\) is Galois, so we may take \(\widetilde S=S\) in Lemma~\ref{lem:cover-curves}. This gives a family of maps \(C_x\to A_x\) over a dense open subset of \(U\). For very general \(x\) the image is a curve and generates the simple abelian variety \(A_x\) up to translation. Thus pullback embeds \(\V\) in the variation with fibres \(\IH^1(\Sigma_x,\W(1))\).

By Proposition~\ref{prop:star} and the irreducibility of \(\V\), the complement of this copy of \(\V\) is constant. Lemma~\ref{lem:cover-curves} identifies the fixed part, giving
\[
 \begin{aligned}
 H^1(C_x,\Q)&\simeq\V_x &&(e=1,\ b_2=23),\\
 H^1(C_x,\Q)^-&\simeq H^1(S,\Q)^-\oplus\V_x &&(e=2).
 \end{aligned}
\]
Taking dimensions gives the genus formulas. For \(e=2\), Proposition~\ref{prop:star} and the decomposition theorem for \(f\) give
\[
 H^1(S,\Q)^-\hookrightarrow\IH^2(\PP^n,\V)(1)
                 \hookrightarrow H^3(X,\Q)(1).
\]

The evaluation \(a:C_\eta\to A_\eta\) induces a homomorphism over \(\eta\), given on geometric points by
\[
 a_*:\operatorname{Pic}^0(C_\eta)\longrightarrow A_\eta,\qquad
 \Bigl[\sum_j m_j p_j\Bigr]\longmapsto\sum_j m_j a(p_j).
\]
This formula is independent of a base point and commutes with Galois action. The homomorphism \(a_*\) is surjective since pullback on \(H^1\) is injective over the smooth open set. For \(e=1\) and \(b_2=23\), both varieties have dimension \(n\). For \(e=2\), the restriction to the Prym is surjective since \(a_*(1-\iota)=2a_*\).

For \(e=2\), restriction is injective on \(H^1(S,\Q)^-\) by Lemma~\ref{lem:cover-curves}, hence also on \(H^1(S,\mathcal O_S)^-\). This is the tangent space of \((1-\iota)\operatorname{Pic}^0(S)\), so \(\dim J_0=u\).

The restriction of \(a_*\) to \(J_0\) is zero. Otherwise the composite from \((1-\iota)\operatorname{Pic}^0(S)_\eta\) to \(A_\eta\) would induce a nonzero map from \(\V\) to a constant local system over a dense open subset of \(U\), contrary to Proposition~\ref{prop:monodromy}. Thus \(a_*\) induces an isogeny on \(\operatorname{Prym}(C_\eta/D_\eta)/J_0\), since \(g(C_\eta)-g(D_\eta)-u=n\).
\end{proof}

\section{K3 Surfaces and the Bound on \texorpdfstring{\(b_2\)}{b2}}\label{sec:k3}

\subsection{Covers of degree two}\label{sec:double}

We retain the hypotheses of Section~\ref{sec:reconstruction} and assume \(n\ge10\). Consider first the case \(e=2\) of Theorem~\ref{thm:surface-cover}. Let \(H_S\) and \(H_Y\) be the pullbacks of \(\mathcal O_Y(1)\) to \(S\) and its smooth quotient \(Y_0\). For general \(x\in \PP^n\), write \(D'=C_x\) and \(D=D'/\iota\) for the pullbacks of \(Y\cap x^\perp\) to \(S\) and \(Y_0\), respectively.

By Propositions~\ref{prop:block-spans} and~\ref{prop:surface}, \(k=\dim W=\deg Y\) and
\[
 H_S^2=2k,\qquad H_Y^2=k,\qquad k\ge n-1.
\]

We first bound \(u\) using the hyperplane sections of \(Y\), then compare \(2u\) with the dimensions of the spin representations of \(\mathfrak{so}(T)\).

\begin{lemma}\label{lem:irregularity-bound}
Let \(U_S=H^0(S,\Omega_S^1)^-\). Then \(u=\dim U_S\le11\).
\end{lemma}

\begin{proof}
We may assume \(u\ge2\). Let \(\beta\) be the number of branch points of \(D'\to D\). By Theorem~\ref{thm:surface-cover}(2), \(g(D')-g(D)=n+u\). Riemann--Hurwitz and adjunction give
\[
 g(D)=n+u+1-\frac{\beta}{2},\qquad K_SH_S=4(n+u)-\beta-2k.
\]
Write \(H_D=H_Y|_D\). The ambient hyperplanes give \(h^0(D,H_D)\ge n\).

Suppose first that the evaluation of \(U_S\) has generic rank two. By Lemma~\ref{lem:cover-curves}, the composite
\[
 U_S\hookrightarrow H^0(D',\Omega_S^1|_{D'})\longrightarrow H^0(D',K_{D'})
\]
is injective. The restrictions generate \(\Omega_S^1|_{D'}\) at a general point of \(D'\).

Choose \(0\ne\alpha\in U_S\) and let \(L\subset\Omega_S^1|_{D'}\) be the saturation of \(\mathcal O_{D'}\cdot(\alpha|_{D'})\). The kernel and image of \(U_S\to H^0(D',\Omega_S^1|_{D'}/L)\) are nonzero. Choose bases \(s_1,\ldots,s_a\) and \(t_1,\ldots,t_b\), respectively, with strictly increasing vanishing orders at a point. Since \(a+b=u\), the \(u-1\) products
\[
 s_1t_1,\ldots,s_1t_b,\ s_2t_b,\ldots,s_at_b
\]
have distinct vanishing orders in \(H^0(D',K_S|_{D'})\) and are linearly independent.

Lifting each \(t_j\) to \(U_S\), we see that the products are restrictions of wedges of anti-invariant one-forms on \(S\). These wedges descend to \(Y_0\), since in quotient coordinates \((z,w)\mapsto(z,w^2)\) the coefficient of \(dz\wedge dw\) is odd in \(w\).

By adjunction \(K_{Y_0}|_D=K_D-H_D\), so \(h^0(D,K_D-H_D)\ge u-1\). Since \(h^0(D,H_D)\ge n\), both divisors are special by Serre duality. Clifford's theorem gives
\[
 n\le h^0(D,H_D)\le1+\frac{k}{2},\qquad
 u-1\le h^0(D,K_D-H_D)\le g(D)-\frac{k}{2}.
\]
As \(g(D)=n+u+1-\beta/2\), we obtain
\[
 2n-2\le k\le k+\beta\le2n+4.
\]
The morphism \(Y_0\to Y\) is birational, so \(D\) normalizes a nondegenerate degree-\(k\) curve in \(\PP^{n-1}\). Since \(n\ge10\), we have \(2(n-2)\le k-1<3(n-2)\). Castelnuovo's bound gives \(g(D)\le 2k-3n+4\), and hence
\[
 u-1\le g(D)-\frac{k}{2}\le \frac{3k}{2}-3n+4\le10.
\]

Suppose now that the evaluation of \(U_S\) has generic rank one. For an Albanese map \(a:S\to\operatorname{Alb}(S)\), the pullbacks of invariant one-forms by \((1-\iota_*)a\) span \(U_S\). Thus \((1-\iota_*)a\) has generic rank one. Its Stein factorization gives a fibration \(S\to C\) over a curve with \(g(C)\ge u\).

Let \(F\) be a general fibre and \(\bar F\) its image in \(Y\). Since \(p_g(S)>0\), we have \(g(F)\ge1\) by adjunction. If \(H_S F=\deg(F\to\bar F)\deg\bar F\le2\), then \(F\) would be a double cover of a line. In that case \(\iota\) would preserve each general fibre and hence act trivially on \(C\). But every form in \(U_S\) comes from \(C\) and is anti-invariant. Thus \(H_S F\ge3\).

The relative canonical divisor of the relatively minimal model over \(C\) is nef \cite[Theorem~41]{Catanese}. Adding an effective exceptional divisor to its pullback gives \(K_{S/C}\), so \(K_{S/C}H_S\ge0\).

If \(H_D\) is special, Clifford's theorem gives \(k\ge2n-2\). Otherwise Riemann--Roch gives \(k\ge g(D)+n-1\). In either case,
\[
 6(u-1)\le(2g(C)-2)H_S F\le K_SH_S
 =4(n+u)-\beta-2k\le4(u+1).
\]
Thus \(u\le5\) in this case.
\end{proof}

\begin{proposition}\label{prop:double-cover-irregularity}
If \(b_2\ge23\), then \(H^{1,0}(S)^-=0\).
\end{proposition}

\begin{proof}
Suppose \(u>0\). Theorem~\ref{thm:surface-cover}(2) gives an inclusion of Hodge structures
\[
 H^1(S,\Q)^-\hookrightarrow H^3(X,\Q)(1).
\]
Since \(H^3(X,\Q)\ne0\), it follows from \cite[Proposition~2.38(i),(ii)]{GKLR} that the special Mumford--Tate Lie algebras of \(H^2(X,\Q)\) and \(H^3(X,\Q)\) agree inside the reduced Looijenga--Lunts--Verbitsky algebra. The Hodge group of \(T\) is \(\operatorname{SO}(T)\) and \(\NS(X)_\Q\) consists of Hodge classes, so \(H^1(S,\Q)^-\) is a representation of \(\mathfrak{so}(T)\).

The Hodge circle acts with weights \(\pm1\) on \(H^1(S,\C)^-\) and \(\pm2\) on the period plane in \(T_\C\). Choose the first Cartan coordinate along this plane. Each highest weight \(\lambda\) satisfies
\[
 \lambda_1=\tfrac12,\qquad |\lambda_j|\le\tfrac12,\qquad
 \lambda_j\in\Z+\tfrac12
\]
by dominance and the weight lattices of types \(\mathrm B\) and \(\mathrm D\). Thus every irreducible summand of \(H^1(S,\C)^-\) is a spin or half-spin representation. Since \(\dim T=b_2-2\ge21\), Lemma~\ref{lem:irregularity-bound} gives the contradiction
\[
 2^{10}\le\dim H^1(S,\C)^-=2u\le22 .
\]
\end{proof}

\begin{proposition}\label{prop:double-k3}
Suppose \(b_2\ge23\). The minimal model \(Z\) of \(S\) is a K3 surface. The map \(S\to Y\) and the involution \(\iota\) descend to \(Z\), and
\[
 b_2=23,\qquad \rho(Z)=1 .
\]
\end{proposition}

\begin{proof}
Let \(p_D\colon D'\to D\) be the restriction of the quotient map \(S\to Y_0\). The ambient hyperplanes give a base-point-free subspace \(W_D\subset H^0(D,H_Y|_D)\) of dimension \(n\), inducing a birational map to the hyperplane section of \(Y\).

By Proposition~\ref{prop:double-cover-irregularity} and Theorem~\ref{thm:surface-cover}(2), \(g(D')-g(D)=n\). Choose \(0\ne\alpha\in H^0(S,K_S)^-\). Equivariant adjunction and the canonical bundle formula for \(p_D\) give
\[
 p_D^*W_D\xrightarrow[\sim]{\ \cdot\alpha|_{D'}\ }H^0(D',K_{D'})^-
 \simeq H^0(D,K_D\otimes\mathcal L_D),
\]
where \(\mathcal L_D^{-1}\) is the anti-invariant summand of \((p_D)_*\mathcal O_{D'}\). The first map is an isomorphism since \(\alpha|_{D'}\ne0\) for general \(D'\) and \(\dim W_D=g(D')-g(D)=n\).

At a ramification point with local equation \(w=z^2\), the anti-invariant generator \(dw/z=2\,dz\) does not vanish. Thus the base divisor of \(|K_D\otimes\mathcal L_D|\) pulls back to \(\operatorname{div}(\alpha|_{D'})\). Removing the base divisor gives the birational map defined by \(W_D\).

Write \(t=\deg\mathcal L_D\) and let \(R\in|\mathcal L_D^{\otimes2}|\) be the reduced branch divisor. Then \(g(D)-1+t=n\). Since \(t\ge0\) and a connected \'etale cover has nontrivial \(\mathcal L_D\), we have \(h^0(D,\mathcal L_D^{-1})=0\). If \(p\) is a base point of \(|K_D\otimes\mathcal L_D|\), Riemann--Roch gives \(h^0(D,\mathcal L_D^{-1}(p))=1\), so for an effective divisor \(E_0\),
\[
 \mathcal L_D\simeq\mathcal O_D(p-E_0),\qquad \deg E_0=1-t\in\{0,1\}.
\]
Since \(R\) is reduced for \(t=1\) and \(E_0\ne p\) for \(t=0\), the divisor \(R+2E_0\in|2p|\) differs from \(2p\).

These divisors span a base-point-free pencil of degree two, since a common point would give a pencil of degree one and \(g(D)=n+1-t\ge n\). For its fibre class \(F_D\), we have \(2E_0\sim(\deg E_0)F_D\) and \(K_D\sim(g(D)-1)F_D\), so
\[
 K_D\otimes\mathcal L_D\simeq\mathcal O_D\bigl((g(D)-1-\deg E_0)F_D+p+E_0\bigr).
\]
Multiplying the pullbacks of sections of \(\mathcal O_{\PP^1}(g(D)-1-\deg E_0)\) by the section with divisor \(p+E_0\) gives \(g(D)-\deg E_0=n\) independent sections. They span \(H^0(D,K_D\otimes\mathcal L_D)\), so the associated map factors through the pencil, contrary to birationality. Thus \(|K_D\otimes\mathcal L_D|\) is base point free and \(K_SH_S=\deg\operatorname{div}(\alpha|_{D'})=0\).

For the contraction \(\pi\colon S\to Z\) to the minimal model, write \(K_S=\pi^*K_Z+E\), where \(E\) is effective and supported on all exceptional curves. Since \(K_Z\) and \(H_S\) are nef,
\[
 0\le(\pi^*K_Z)H_S\le K_SH_S=0,\qquad EH_S=0.
\]
As \(H_S^2>0\) and \(K_Z^2\ge0\), the Hodge index theorem implies \(K_Z\equiv0\). Hence \(K_Z\simeq\mathcal O_Z\) since \(p_g(Z)>0\). The equality \(EH_S=0\) implies that \(S\to Y\) contracts every exceptional curve of \(\pi\) and so descends to \(Z\).

The involution descends by uniqueness of the minimal model. If \(Z\) were an abelian surface, the action of \(\iota\) by \(-1\) on \(H^{2,0}(Z)=\bigwedge^2H^{1,0}(Z)\) would force \(H^{1,0}(Z)^-\ne0\). Since \(H^{1,0}(S)^-=0\), \(Z\) is a K3 surface.

Since \(p_g(S)=1\) and \(T\hookrightarrow H^2(S,\Q)^-\), Lemma~\ref{lem:surface-pg-one} gives \(21\le b_2-2=\dim T\le22-\rho(Z)\le21\). Thus \(b_2=23\) and \(\rho(Z)=1\).
\end{proof}

\begin{corollary}\label{cor:upper-bound}
Let \(X\) be an IHS manifold of dimension \(2n\ge20\) admitting a Lagrangian fibration. Then \(b_2(X)\le23\).
\end{corollary}

\begin{proof}
Suppose \(b_2(X)\ge23\). On a very general projective deformation as in Lemma~\ref{lem:projective-model}, Propositions~\ref{prop:hyperplanes} and~\ref{prop:curve-selection} give an evaluation map whose image is a curve. By Theorem~\ref{thm:surface-cover}, \(e=1\) or \(2\), and \(b_2=23\) if \(e=1\). If \(e=2\), the same equality follows from Proposition~\ref{prop:double-k3}.
\end{proof}

\subsection{Covers of degree one}\label{sec:degree-one}

Assume \(n\ge10\), \(b_2=23\) and \(e=1\). We use integral monodromy to show that the Jacobian and \(A_\eta\) in Theorem~\ref{thm:surface-cover}(1) are isomorphic over \(\eta\).

\begin{proposition}\label{prop:degree-one-surface}
The surface \(Y\subset (\PP^n)^\vee\) is a K3 surface with \(\rho(Y)=1\). Its embedding is given by \(|h|\), where \(h=\mathcal O_Y(1)\) and \(h^2=2n-2\).
\end{proposition}

\begin{proof}
Let \(\pi:S\to S_{\min}\) be the contraction to the minimal model and \(H_S\) the pullback of \(\mathcal O_Y(1)\) to \(S\). By Theorem~\ref{thm:surface-cover}(1), \(S_{\min}\) is a K3 surface of Picard number one and a general hyperplane curve \(C_x\subset S\) has genus \(n\).

Choose \(0\ne\alpha\in H^0(S,K_S)\). For general \(C_x\), adjunction gives an injection
\[
  H^0(C_x,H_S|_{C_x})\xrightarrow{\ \cdot\alpha|_{C_x}\ }H^0(C_x,K_{C_x}).
\]
The restricted hyperplanes span a subspace of dimension \(n=g(C_x)\), so this map is an isomorphism. The divisor sequence then gives \(n+1\le h^0(S,H_S)\le1+h^0(C_x,H_S|_{C_x})=n+1\). Since \(|K_{C_x}|\) is base point free, \(\alpha\) has no zero on \(C_x\), whence \(K_S\cdot H_S=0\).

As the pullback of a nowhere vanishing two-form on \(S_{\min}\), \(\alpha\) vanishes precisely along the exceptional curves of \(\pi\). Since \(H_S\) is nef and \(K_S\cdot H_S=0\), we have \(H_S\cdot E=0\) for every exceptional curve \(E\). Thus \(H_S=\pi^*h\) by the Picard group decomposition for blowups. By adjunction \(h^2=2n-2\), and \(h\) is ample since it is nef and \(\rho(S_{\min})=1\).

Write \(h=dH\), where \(H\) is the ample generator of \(\operatorname{Pic}(S_{\min})\). For each nonzero effective divisor \(D\) on \(S_{\min}\) we have
\[
  h\cdot D\ge dH^2=\sqrt{(2n-2)H^2}\ge 6
\]
because \(H^2\ge2\) and \(n\ge10\). If \(h\) were not very ample, Knutsen's criterion \cite[Theorem~1.1]{Knutsen} would give a nonzero effective \(D\) with \(h\cdot D\le4\). Thus \(|h|\) embeds \(S_{\min}\) with image \(Y\).
\end{proof}

\begin{lemma}\label{lem:integral-jacobians}
For \(x\in|h|\simeq\PP^n\), let \(C_x\) be the corresponding hyperplane section of \(Y\).
\begin{enumerate}
\item \(C_x\) is geometrically integral for every \(x\in|h|\) of codimension at most two.
\item \(\operatorname{Pic}^0(C_\eta)\simeq A_\eta\) as abelian varieties over \(\eta\).
\end{enumerate}
\end{lemma}

\begin{proof}
Write \(h=dH\) as in the proof of Proposition~\ref{prop:degree-one-surface}. If \(d=1\), every member of \(|h|\) is integral. For \(d\ge2\), every nonintegral member is a sum of divisors of classes \(aH\) and \((d-a)H\) for some \(1\le a<d\). By Riemann--Roch and Kodaira vanishing, the image of \(|aH|\times |(d-a)H|\to |dH|\) has codimension at least
\[
 a(d-a)H^2-1\ge(d-1)H^2-1\ge3,
\]
since \(H^2\in2\Z_{>0}\) and \(d^2H^2\ge18\). The same argument applies after any algebraically closed field extension, since the Picard scheme of a K3 surface is discrete.

A general pencil is Lefschetz by \cite[Expos\'e~XVII, Theorem~2.5.2]{KatzLefschetz} and has integral members by (1). It meets the discriminant, since the blowup of \(Y\) at the base points has positive Euler characteristic whereas a smooth genus-\(n\) fibration over \(\PP^1\) has Euler characteristic \(2(2-2n)<0\). Thus the discriminant is a hypersurface.

Since \(C_\eta\) avoids the images of the exceptional curves, \(S\to Y\) is an isomorphism over \(C_\eta\). Over a connected dense open \(U'\subset U\) of smooth curves, the isogeny of Theorem~\ref{thm:surface-cover}(1) extends to an isogeny \(J\to A\) from the relative Jacobian. For \(x\in U'\) on the pencil, write \(N=H_1(C_x,\Z)\) with intersection pairing \(E\). Let \(\Gamma\subset N_\Q\) be the inverse image of \(H_1(A_x,\Z)\) under the induced rational isomorphism.

The blowup of \(Y\) at the base points is simply connected and the pencil has a section. Hence its vanishing cycles generate \(N\) by \cite[Lemma~4.3]{KobayashiMonden}. Each cycle is primitive because the corresponding nodal fibre is irreducible.

The vanishing lines form one monodromy orbit, since the hyperplanes cutting out curves with one ordinary node form a connected open subset of the dual hypersurface. The inclusion of \(U'\) in the smooth hyperplane locus induces a surjection on fundamental groups, so \(\Gamma\) is invariant under monodromy on that locus.

Since \(N\subseteq\Gamma\), transitivity gives an integer \(m\ge1\) such that \(\Gamma\cap\Q\delta=\frac1m\Z\delta\) for every vanishing cycle \(\delta\). These cycles generate \(N\), so \(N\subseteq m\Gamma\). For \(z\in m\Gamma\), Picard--Lefschetz gives
\[
 \pm E(z,\delta)\delta=(T_\delta-1)z\in m\Gamma\cap\Q\delta=\Z\delta.
\]
Thus \(E(m\Gamma,N)\subseteq\Z\), so \(m\Gamma=N\) by unimodularity. The kernel of \(J\to A\) and \(J[m]\) are finite \'etale subgroups with the same fibre at \(x\). They coincide since \(U'\) is connected. Factoring through multiplication by \(m\) gives \(J\simeq A|_{U'}\).
\end{proof}

\subsection{Torsors under the Jacobian}

Huybrechts and Mattei~\cite[Theorem~1.1]{HuybrechtsMatteiTateShaK3} classify Jacobian torsors admitting a good hyperk\"ahler model when the polarization is primitive. For arbitrary \(h\) as above, we use local points in codimension one to identify \(X_\eta\) with a component of a twisted Picard space.

For the next two lemmas, let \(S\) be a smooth connected projective surface and \(B\) a base-point-free linear system on \(S\) of dimension at least two. Let \(p:I\to B\) be its universal curve and write \(K\) for the function field of \(B\). Suppose \(p\) is flat, its fibres over points of codimension at most two are geometrically integral, and its generic fibre \(C/K\) is smooth.

We write \(\operatorname{Br}(V)=H^2_{\et}(V,\mathbb G_m)_{\mathrm{tors}}\) for the cohomological Brauer group of a scheme \(V\).

\begin{lemma}\label{lem:torsion-pullback}
Let \(U'\subset B\) be open with \(\operatorname{codim}_B(B\setminus U')\ge2\), and let \(I'=p^{-1}(U')\). Pullback induces an injection
\[
 p^*:H^3_{\et}(U',\mathbb G_m)_{\mathrm{tors}}\hookrightarrow H^3_{\et}(I',\mathbb G_m)_{\mathrm{tors}}.
\]
\end{lemma}

\begin{proof}
Since \(I'\) is regular and integral, \(H^2_{\et}(I',\mathbb G_m)=\operatorname{Br}(I')\) by~\cite[Proposition~1.4]{GrothendieckBrauerII}. Let \(\xi\in\ker p^*\) satisfy \(r\xi=0\) for some \(r>0\). The Kummer sequence gives a lift \(u\in H^3_{\et}(U',\boldsymbol\mu_r)\) of \(\xi\) such that
\[
 p^*u\in\im\bigl(\operatorname{Br}(I')/r\longrightarrow H^3_{\et}(I',\boldsymbol\mu_r)\bigr).
\]
The incidence \(I\) is a projective bundle over \(S\), and \(I\setminus I'\) has codimension at least two by flatness. By purity~\cite[Theorem~1.1]{CesnaviciusPurity}, restriction induces \(\operatorname{Br}(I)\simeq\operatorname{Br}(I')\), so \(p^*u\) extends to \(I\).

Write \(\Delta=B\setminus U'\). By purity we may discard a subset of codimension at least three in \(B\) so that the codimension-two components of \(\Delta\) are smooth and disjoint. A choice of primitive \(r\)-th root of unity then identifies \(H^4_{\Delta,\et}(B,\boldsymbol\mu_r)\) with \(\bigoplus_D\Z/r\), where \(D\) runs over these components.

Over a general point of \(D\), \(p\) has a local analytic section through a smooth point of the integral fibre. By comparison, restricting a pullback along this section over a transverse complex disk of dimension two recovers the \(D\)-component. Hence
\[
 p^*:H^4_{\Delta,\et}(B,\boldsymbol\mu_r)\hookrightarrow H^4_{p^{-1}\Delta,\et}(I,\boldsymbol\mu_r).
\]
Since \(p^*(\partial u)=\partial(p^*u)=0\), localization and \(H^3_{\et}(B,\boldsymbol\mu_r)=0\) give \(u=0\).
\end{proof}

\begin{lemma}\label{lem:twisted-picard-generic}
Let \(Z\) be a torsor under \(\operatorname{Pic}^0(C)\) over \(K\). Suppose that for every prime divisor \(D\subset B\),
\[
 Z\bigl(\operatorname{Frac}\mathcal O^{\mathrm{sh}}_{B,D}\bigr)\ne\varnothing .
\]
Then there is an \(\alpha\in\operatorname{Br}(S)\) such that \(Z\) is isomorphic to a degree component of the Picard space of \(\alpha|_C\)-twisted line bundles.
\end{lemma}

\begin{proof}
Let \(M=\operatorname{Pic}(C_{\overline K})\) with its Galois action, and let \(j:\operatorname{Spec}K\to B\) be the generic point. Since \(Z\) splits over a finite extension, the image of \([Z]\) in \(H^1(K,M)\) is torsion. By local solubility, the corresponding section of \(R^1j_*M\) vanishes at every geometric point over a point of codimension at most one.

Since the section vanishes on an \'etale neighbourhood of each such point, we may choose an open \(U'\subset B\) on which it vanishes, with \(\operatorname{codim}_B(B\setminus U')\ge2\) and all fibres of \(p\) geometrically integral over \(U'\). Leray for \(j\) gives
\[
 0\longrightarrow H^1_{\et}(U',j_*M)\longrightarrow H^1(K,M)
 \longrightarrow H^0_{\et}(U',R^1j_*M).
\]
The image of \([Z]\) in \(H^1(K,M)\) therefore lifts to a torsion class \(\zeta\in H^1_{\et}(U',j_*M)\).

We claim that restriction to the generic fibre induces an isomorphism \(R^1p_*\mathbb G_m\simeq j_*M\) on \(U'\). Let \(W\to U'\) be \'etale with \(W\) integral, and write \(F=\C(W)\). The obstruction to descending an invariant line bundle class on \(C_{\overline F}\) lies in
\[
 \ker\bigl(\operatorname{Br}(F)\longrightarrow\operatorname{Br}(C_F)\bigr).
\]
For each prime divisor \(D\subset W\), its inverse image \(D'\) in \(I\times_B W\) is a prime divisor of multiplicity one by geometric integrality of the fibres. Since \(\C(D')/\C(D)\) is regular, the restriction
\[
 H^1(\C(D),\Q/\Z)\longrightarrow H^1(\C(D'),\Q/\Z)
\]
is injective. By compatibility of residues, the obstruction has zero residue along \(D\), hence lies in \(\operatorname{Br}(W)\) by purity~\cite[Lemmas~2.1--2.2]{Alexandrou}.

Choose an \'etale cover \(\{W_i\to W\}\) by integral schemes on which the obstruction vanishes. Over \(F_i=\C(W_i)\) the class is represented by a line bundle on \(C_{F_i}\). The closure of a divisor representing this bundle is Cartier on the regular scheme \(I\times_B W_i\). This proves surjectivity as a map of sheaves.

For injectivity, we may work \'etale locally on \(W\) and represent a section of \(R^1p_*\mathbb G_m\) by a line bundle on \(I\times_B W\). If the bundle is trivial on \(C_{\overline F}\), it is trivial on \(C_F\) by Hilbert~90. The divisor of a generic trivialization is vertical, hence pulled back from \(W\) by flatness and integrality over prime divisors. The class of the line bundle in \(R^1p_*\mathbb G_m\) is therefore zero. Properness and geometric integrality of the fibres also give \(p_*\mathbb G_m=\mathbb G_m\) on \(U'\).

Write \(I'=p^{-1}(U')\). The image of the Leray differential
\[
 d_2^{1,1}\colon H^1_{\et}(U',R^1p_*\mathbb G_m)\longrightarrow H^3_{\et}(U',\mathbb G_m)
\]
lies in the kernel of pullback to \(I'\). Since \(\zeta\) is torsion, Lemma~\ref{lem:torsion-pullback} gives \(d_2^{1,1}(\zeta)=0\). In the Leray filtration,
\[
 \ker d_2^{1,1}=E_\infty^{1,1}=F^1H^2_{\et}(I',\mathbb G_m)/F^2H^2_{\et}(I',\mathbb G_m).
\]
Choose a lift of \(\zeta\) to \(F^1H^2_{\et}(I',\mathbb G_m)\). By purity and the projective bundle formula, this lift determines a class \(\alpha\in\operatorname{Br}(S)\) via
\[
 \operatorname{Br}(I')\simeq \operatorname{Br}(I)\simeq \operatorname{Br}(S).
\]
Over \(K\) the Leray map is the Hochschild--Serre edge map by functoriality. By \cite[Proposition~3.5]{HuybrechtsMattei}, the \(M\)-torsor of geometric isomorphism classes of \(\alpha|_C\)-twisted line bundles represents the image of \([Z]\) in \(H^1(K,M)\).

Over \(\overline K\), tensoring by the inverse of a fixed twisted line bundle identifies the twisted Picard space with the ordinary Picard space. The Galois group acts on the set of components by translations through a continuous homomorphism to \(\Z\). Its image is finite, hence trivial. Thus each component is a torsor under \(\operatorname{Pic}^0(C)\) over \(K\).

The degree exact sequence gives
\[
 \ker\bigl(H^1(K,\operatorname{Pic}^0(C))\longrightarrow H^1(K,M)\bigr)
 =\bigl\langle[\operatorname{Pic}^1(C)]\bigr\rangle .
\]
Since consecutive components differ by \([\operatorname{Pic}^1(C)]\), one of them represents \([Z]\).
\end{proof}

\subsection{Moduli of stable objects}

\begin{proposition}\label{prop:degree-one-type}
If \(n\ge10\), \(b_2=23\) and \(e=1\), then \(X\) is of \(K3^{[n]}\)-type.
\end{proposition}

\begin{proof}
By Lemma~\ref{lem:integral-jacobians}(2), \(X_\eta\) is a torsor under \(\operatorname{Pic}^0(C_\eta)\). Since \(X\) is projective with \(\rho(X)=2\), the geometric generic fibre over any prime divisor \(D\subset\PP^n\) is reduced by \cite[Corollary~1.2]{KOS}. A smooth point over the separably closed residue field of \(\mathcal O^{\mathrm{sh}}_{\PP^n,D}\) lifts by flatness and Hensel's lemma to give \(X_\eta(\operatorname{Frac}\mathcal O^{\mathrm{sh}}_{\PP^n,D})\ne\varnothing\).

The universal curve is flat as a relative effective Cartier divisor in \(Y\times |h|\), with geometrically integral fibres in codimension at most two by Lemma~\ref{lem:integral-jacobians}(1). Lemma~\ref{lem:twisted-picard-generic} identifies \(X_\eta\) over \(\eta\) with a degree component of the \(\alpha|_{C_\eta}\)-twisted Picard space for some \(\alpha\in\operatorname{Br}(Y)\).

Over a connected open set of smooth members of \(|h|\), the chosen component extends to a family \(P\) with generic fibre \(X_\eta\). Choose a rational \(B\)-field lift \(B_0\) of \(\alpha\). For \(i:C_x\hookrightarrow Y\) and a twisted line bundle \(L\) parametrized by \(P_x\), let \(v=v^{B_0}(i_*L)\) be the twisted Mukai vector. The vector \(v\) is constant on \(P\), since local universal families differ by tensoring with line bundles from the parameter space.

Let \(H\) be the ample generator of \(\operatorname{Pic}(Y)\). Then
\[
 e^{-B_0}v=(0,h,a_v),\qquad v^2=h^2=2n-2 .
\]
For an algebraic Mukai vector \(w\), write \(e^{-B_0}w=(r,c,a)\) and \(y=c\cdot H\), so \(c\in\Q H\). Write \(y_v=h\cdot H\) and choose \(t>0\) with
\[
 t^2\notin\Q,\qquad t^2H^2>h^2+2+2|a_v|.
\]
The tilt at slope zero for the \(B_0\)-shifted degree and the central charge
\[
 Z_t(w)=\langle e^{B_0+itH},w\rangle
       =\frac{rt^2H^2}{2}-a+ity
\]
define a stability condition \(\sigma_t\in\operatorname{Stab}^{\dagger}(Y,\alpha)\) \cite[Remark~3.5(i), Proposition~3.6 and Definition~3.7]{HuybrechtsMacriStellari}.

If \(Z_t(w)\) lies on the positive ray through \(Z_t(v)\), then \(y>0\) and
\[
 y_v\left(\frac{rt^2H^2}{2}-a\right)=-ya_v .
\]
Since \(t^2\) is irrational, \(r=0\) and \(w=(y/y_v)v\). Thus \(\sigma_t\) is generic for every integral class in \(\Q_{>0}v\).

We claim that \(E=i_*L\) is \(\sigma_t\)-stable. Otherwise the first term of the Harder--Narasimhan filtration of \(E\) contains a stable subobject \(F\subsetneq E\) of phase at least \(\arg Z_t(E)/\pi\). For the quotient \(Q\) in the tilted heart, ordinary cohomology gives \(\mathcal H^{-1}(F)=0\) and
\[
 0\to\mathcal H^{-1}(Q)\to F\to E\to\mathcal H^0(Q)\to0 ,
\]
where \(\mathcal H^{-1}(Q)\) is torsion-free. If \(\rk F=0\), then \(F\) is a proper subsheaf of \(E\) with quotient of finite length \(\ell>0\). Thus \(Z_t(F)=Z_t(E)+\ell\), contrary to the phase inequality.

Suppose \(\rk F=r>0\) and write \(w=v^{B_0}(F)\). Stability, Serre duality and Riemann--Roch give \(c^2-2ra=w^2\ge-2\). Since \(0\le y\le y_v\) and \(c\in\Q H\), we have \(c^2\le h^2\), whence
\[
 \operatorname{Re}Z_t(F)\ge\frac{rt^2H^2}{2}-\frac{c^2+2}{2r}
 \ge\frac{t^2H^2-h^2-2}{2}>|a_v|.
\]
Since \(Z_t(F)\notin\mathbb R_{>0}\), we have \(0<y\le y_v\). Hence \(\operatorname{Re}Z_t(F)/y>-a_v/y_v\), so \(F\) has smaller phase, a contradiction.

For an integral class \(w\in\Q_{>0}v\), let \(M_{\sigma_t}(w)\) be the good moduli space of the stack of \(\sigma_t\)-semistable objects of class \(w\) and phase in \((0,1]\)~\cite[Theorem~1.6(2)]{Sacca}. Pushing forward the universal twisted line bundle gives a morphism from the \(\mathbb G_m\)-gerbe of twisted line bundles over \(P\) to the stack of stable objects. By \'etale descent the composite with the moduli map induces a morphism \(P\to M_{\sigma_t}(v)\). It is injective on geometric points since \(i_*L\) determines \(C_x\) and \(L\).

By \cite[Theorem~2.15 and the discussion preceding it]{BayerMacri}, \(M_{\sigma_t}(v)\) is irreducible and projective of dimension \(v^2+2=2n=\dim P\). Thus \(M_{\sigma_t}(v)\) is birational to \(P\), hence to \(X\).

Suppose \(v=mv_0\) with \(m\ge2\) and \(v_0\) primitive. Write \(M_j=M_{\sigma_t}(jv_0)\) and \(d=v_0^2\). Then \(d\ge2\) is even and \(m^2d=2n-2\ge18\). By \cite[Theorem~2.15]{BayerMacri}, \(\dim M_j=j^2d+2\) and there is a stable object \(F_0\) of class \(v_0\). Since \((m,d)\ne(2,2)\), the smooth locus of \(M_m\) is the stable locus \cite[Theorem~7.1]{Sacca}. In particular \([F_0^{\oplus m}]\) is singular.

By genericity, the Jordan--H\"older factors of a strictly semistable object have classes in \(\Z_{>0}v_0\). Thus the singular locus is covered by the images of the direct sum maps \(M_j\times M_{m-j}\to M_m\), \(1\le j<m\). Each image has codimension at least
\[
 \dim M_m-\dim M_j-\dim M_{m-j}
 =2j(m-j)d-2\ge 2(m-1)d-2\ge6 .
\]
By \cite[Theorem~3.10 and the discussion preceding Theorem~2.15]{BayerMacri}, \(M_m\) is \(\Q\)-factorial with symplectic singularities. Namikawa's criterion \cite[Lemma~5.6]{Sacca} shows that \(M_m\) has terminal singularities. Since \(M_m\) is birational to \(X\), it is smooth by \cite[Proposition~6.5]{GLR}, a contradiction.

Therefore \(v\) is primitive, and \(M_{\sigma_t}(v)\) is of \(K3^{[n]}\)-type by \cite[Theorem~3.6(a)]{BayerMacri}. Since \(X\) and \(M_{\sigma_t}(v)\) are birational projective IHS manifolds, they are deformation equivalent by~\cite[Theorem~4.6]{HuybrechtsBasic}.
\end{proof}

\section{Prym Varieties of Double Planes}\label{prym:section}

\begin{proposition}\label{prop:double-plane}
In the notation of Subsection~\ref{sec:double}, suppose \(n\ge10\), \(b_2\ge23\) and \(e=2\). Let \(Z\) be the K3 surface of Proposition~\ref{prop:double-k3}.
\begin{enumerate}
\item The map \(Z\to Y\subset(\PP^n)^\vee\) is the composite of a double cover \(Z\to\PP^2\) branched along a smooth sextic \(R\) and the \(m\)-th Veronese embedding for some \(m>0\). In particular,
\[
 \PP^n=|\mathcal O_{\PP^2}(m)|,\qquad n=\frac{m(m+3)}2.
\]
\item The generic plane curve \(D_\eta\) of degree \(m\) meets \(R\) in the \(6m\) branch points of \(C_\eta\to D_\eta\). Over \(\eta\), \(A_\eta\) is isogenous to \(\operatorname{Prym}(C_\eta/D_\eta)\).
\end{enumerate}
\end{proposition}

\begin{proof}
The involution on \(Z\) acts by \(-1\) on \(H^{2,0}(Z)\). At a fixed point the derivative has eigenvalues \(1,-1\), so in linearized coordinates the quotient map is \((z,w)\mapsto(z,w^2)\). Hence \(Q_Z=Z/\iota\) is smooth. The induced morphism \(Q_Z\to Y\) is birational. The pullback \(L_Q\) of \(\mathcal O_Y(1)\) to \(Q_Z\) is therefore big and base point free.

Pullback and the action of \(\iota\) on \(H^{2,0}(Z)\) give
\[
 q(Q_Z)=p_g(Q_Z)=0,\qquad 1\le b_2(Q_Z)\le\dim H^2(Z,\Q)^\iota\le\rho(Z)=1.
\]

An \'etale double cover would give
\[
 24=\chi_{\mathrm{top}}(Z)=2\chi_{\mathrm{top}}(Q_Z)=6.
\]
Hence the branch divisor \(R\) is nonempty. Since \(K_Z\simeq\mathcal O_Z\) and pullback is injective on numerical classes, the double cover formula gives \(2K_{Q_Z}+R\equiv0\). Thus \(K_{Q_Z}H=-RH/2<0\) for any ample class \(H\), so \(\kappa(Q_Z)=-\infty\). Since \(q(Q_Z)=0\) and \(b_2(Q_Z)=1\), the classification of surfaces gives \(Q_Z\simeq\PP^2\) and \(\deg R=6\).

Write \(L_Q=\mathcal O_{\PP^2}(m)\). By Bertini on \(Q_Z\) and on \(R\), the pullback \(D\subset Q_Z\) of a general hyperplane section of \(Y\) is smooth and meets \(R\) transversely. Its inverse image \(D'\) in \(Z\) avoids the images of the exceptional curves of \(S\to Z\), and \(D'\to D\) has \(D\cdot R=6m\) branch points. Since \(u=0\) by Proposition~\ref{prop:double-cover-irregularity}, Theorem~\ref{thm:surface-cover}(2) and Riemann--Hurwitz give
\[
 n=g(D')-g(D)=g(D)-1+3m=\frac{m(m+3)}2 .
\]
As \(Y\) is nondegenerate and \(h^0(\PP^2,L_Q)=n+1\), the hyperplanes give the complete linear system. The isogeny follows from Theorem~\ref{thm:surface-cover}(2).
\end{proof}

\subsection{Saturation of vanishing cycles}\label{sec:saturation}

Let \(X\) and \(B\) be smooth complex algebraic varieties with \(\dim B=n\), and let \(\sigma\) be an algebraic symplectic form on \(X\). Let \(f\colon X\to B\) be a flat projective Lagrangian fibration with connected fibres. Assume that the fibre over a general point of each irreducible hypersurface in \(B\) has a component of multiplicity one.

Let \(p:\mathcal C\to B'\) be a flat projective family of connected nodal curves over a nonempty Zariski open subset \(B'\subseteq B\), with smooth generic fibre. Write \(J=\operatorname{Pic}^0_{\mathcal C/B'}\) for the smooth relative Picard group of multidegree zero and \(A\) for the abelian scheme of translations over the open set where \(f\) is smooth. Fix a surjective homomorphism \(J_\eta\to A_\eta\) over the generic point \(\eta\) of \(B\).

\begin{lemma}\label{prym:extend}\samepage
On some open subset \(B^\circ\subseteq B'\) with \(\operatorname{codim}_{B'}(B'\setminus B^\circ)\ge2\), \(J_\eta\to A_\eta\) extends to a homomorphism \(J|_{B^\circ}\to G\) into the N\'eron model of \(A\) over \(B^\circ\). The group \(G\) acts on \(f^{-1}(B^\circ)\) with affine stabilizers. For every \(b\in B^\circ\), \(X_b\) has a smooth point and \(\dim(G_b^\circ)_{\mathrm{aff}}\le1\).
\end{lemma}

\begin{proof}
Let \(B^\circ\subseteq B'\) be the image of the smooth locus of \(f\) over \(B'\). By flatness and the multiplicity-one hypothesis, \(B^\circ\) contains every codimension-one point of \(B'\). Every fibre over \(B^\circ\) has a smooth point, so the N\'eron model \(G\) of \(A\) exists over \(B^\circ\) by~\cite[Theorem~1.2(2)]{KimAut}. By \(\delta\)-regularity the locus where \(\dim(G_b^\circ)_{\mathrm{aff}}\ge2\) has codimension at least two. After removing this locus from \(B^\circ\), the group \(G\) acts regularly on \(f^{-1}(B^\circ)\) with affine stabilizers~\cite[Theorem~1.3 and Lemma~A.42(2)]{KimAut}.

Let \(U\subseteq B^\circ\) be the open set where \(f\) is smooth and write
\[
 V=\operatorname{Dom}(J_U\dashrightarrow G_U),\qquad U_1=\im(V\to U).
\]
Since \(G_U\to U\) is proper, \(V\) contains every codimension-one point of \(J_U\). By smoothness of \(J_U\to U\), \(U_1\) is open and the generic point of each fibre over a codimension-one point of \(U\) has codimension one in \(J_U\). Thus \(\operatorname{codim}_U(U\setminus U_1)\ge2\).

Remove \(\overline{U\setminus U_1}\) from \(B^\circ\), again in codimension at least two. As the fibres of \(J\) are smooth and connected, \(V\) is dense in each fibre over \(U_1\). Weil's extension theorem \cite[\S4.4, Theorem~1]{BLR} extends the map to \(J_{U_1}\to G_{U_1}\). By smoothness of \(J\) and the N\'eron mapping property, this morphism extends uniquely to \(J|_{B^\circ}\to G\). Uniqueness implies that the extension respects the group law.
\end{proof}

Fix a small polydisk \(\Delta\subset B'\) on which the discriminant of \(p\) consists of \(k\) transverse smooth branches \(t_i=0\) and each node has local equation \(z_aw_a=t_{\nu(a)}\) for some \(\nu(a)\in\{1,\ldots,k\}\).

Let \(U_0\subset\Delta\) be the open set where \(p\) and \(f\) are smooth and \(J\to A\) is defined. Choose \(b_0\in U_0\) and identify \(\Gamma=H_1(X_{b_0},\Z)\) with \(H_1(A_{b_0},\Z)\) by translation. For meridians in \(U_0\) about the branches \(t_i=0\), suppose the monodromies \(T_i\) on \(\Gamma\) satisfy
\[
 \im(T_i-1:\Gamma_\Q\to\Gamma_\Q)=\Q v_i,\qquad \dim_\Q\sum_i\Q v_i=k .
\]
Take \(v_i\) primitive in \(\Gamma\) and write \(\Gamma_0=\Gamma\cap\sum_i\Q v_i\).

\begin{lemma}\label{prym:periods}
The translations by \((\Gamma_0)_{\mathbb R}/\Gamma_0\) on smooth fibres extend to a holomorphic action of \((\Gamma_0)_\C/\Gamma_0\) over \(\Delta\) that preserves \(\sigma\). Its fixed locus meets every fibre over \(t_1=\cdots=t_k=0\).
\end{lemma}

\begin{proof}
The homomorphism \(J\to A\) over \(U_0\) induces a monodromy-equivariant map \(\rho:H_1(\mathcal C_{b_0},\Z)\to\Gamma\) which is surjective over \(\Q\). The kernel of
\[
 \pi_1(U_0,b_0)\twoheadrightarrow\pi_1\bigl(\Delta\setminus\textstyle\bigcup_i\{t_i=0\},b_0\bigr)\simeq\Z^k
\]
acts trivially on \(H_1(\mathcal C_{b_0},\Q)\), hence on \(\Gamma_\Q\) and on \(\Gamma\). Thus \(T_i\) depends only on the branch.

For each node \(z_aw_a=t_{\nu(a)}\), let \(c_a\) be its vanishing circle. Write \(E\) for the intersection pairing on \(H_1(\mathcal C_{b_0},\Q)\) and \(S_i\) for the monodromy about \(t_i=0\). Since the twists about the \(c_a\) with \(\nu(a)=i\) have the same sign, the Picard--Lefschetz formula gives, for \(u\in H_1(\mathcal C_{b_0},\Q)\),
\[
 (S_i-1)u=\pm\sum_{\nu(a)=i} E(u,c_a)c_a,\qquad
 E\bigl(u,(S_i-1)u\bigr)=\pm\sum_{\nu(a)=i} E(u,c_a)^2 .
\]
The second equality gives \(\ker(S_i-1)=(\sum_{\nu(a)=i}\Q c_a)^\perp\). Thus the \(c_a\) with \(\nu(a)=i\) span a space of dimension \(\rk(S_i-1)\) containing \(\im(S_i-1)\). Since \(\rho S_i=T_i\rho\) and \(\rho_\Q\) is surjective,
\[
 \sum_{\nu(a)=i}\Q\rho(c_a)=\rho_\Q(\im(S_i-1))=\im(T_i-1)=\Q v_i .
\]
For each \(i\), choose \(c_a\) with \(\nu(a)=i\) and \(\rho(c_a)=m_i v_i\ne0\). Then \(m_i\in\Z\) by primitivity of \(v_i\). The vanishing circles are disjoint, so every \(S_j\) fixes their classes. Hence monodromy fixes \(\Gamma_0\) pointwise.

For \(v\in\Gamma_0\), let \(\xi_v\) be the translation field over \(U_0\) whose flow traces a loop of class \(v\) in time one. To extend \(\xi_{v_i}\), glue trivial line bundles on a coordinate neighbourhood of the chosen node and the complement of a smaller closed neighbourhood, using \(\exp(2\pi\mathrm{i}s)\) and \(1\) on the two components of the overlap. Differentiating at \(s=0\) gives a section of \(\operatorname{Lie}J=R^1p_*\mathcal O_{\mathcal C}\) \cite[\S8.4, Theorem~1(a) and \S9.4, Theorem~1]{BLR}.

On a smooth fibre the integral cocycle \((1,0)\) evaluates on \(u\) as \(\pm E(u,c_a)\). Orient \(c_a\) so that the derivative represents its period. Under the differential of \(J\to G\) in Lemma~\ref{prym:extend}, the section induces \(m_i\xi_{v_i}\) over \(U_0\cap B^\circ\). Dividing by \(m_i\) therefore extends \(\xi_{v_i}\) over \(B^\circ\cap\Delta\).

On each smooth fibre, \(\iota_{\xi_{v_i}}\sigma\) is horizontal since the fibre is Lagrangian, and its coefficients are constant by compactness and connectedness. Thus \(\iota_{\xi_{v_i}}\sigma=f^*\alpha_{v_i}\). Pullback by local sections of \(f\) through smooth points extends \(\alpha_{v_i}\) to \(B^\circ\cap\Delta\), and Hartogs' theorem extends it to \(\Delta\). Since the \(v_i\) form a basis of \((\Gamma_0)_\C\), we may extend \(v\mapsto\alpha_v\) by linearity and define \(\xi_v\) on \(f^{-1}(\Delta)\) by
\[
 \iota_{\xi_v}\sigma=f^*\alpha_v .
\]

The fields \(\xi_v\) are vertical and commute on the smooth fibres, hence everywhere. Their flows are complete by compactness of the fibres. For \(v\in\Gamma_0\), the time-one map \(\Phi_v\) is the identity on smooth fibres and thus on \(f^{-1}(\Delta)\). Since the flow fixes \(f^*d\alpha_v\), Cartan's formula gives
\[
 \mathcal L_{\xi_v}\sigma=f^*d\alpha_v,\qquad
 0=\Phi_v^*\sigma-\sigma=f^*d\alpha_v .
\]
Thus \(d\alpha_v=0\) for \(v\in\Gamma_0\), hence for \(v\in(\Gamma_0)_\C\) by linearity. The action of \((\Gamma_0)_\C/\Gamma_0\) preserves \(\sigma\). Its compact real torus acts faithfully on a smooth fibre since \((\Gamma_0)_{\mathbb R}\cap\Gamma=\Gamma_0\).

For general \(b\) on \(t_i=0\), varying the gluing scalar at the chosen node on the normalization of \(\mathcal C_b\) gives a homomorphism \(\mathbb G_m\to J_b\). A nonzero multiple of \(\xi_{v_i}\) generates the induced \(\mathbb G_m\)-action on \(X_b\). Properness of the fibre gives a fixed point. Since the zero locus of \(\xi_{v_i}\) is proper over the base, it meets every fibre over \(t_i=0\).

Fix \(b\) with \(t_1(b)=\cdots=t_k(b)=0\). For each \(i\) choose a zero \(x_i\in X_b\) of \(\xi_{v_i}\). The graphs of the flow of \(\xi_{v_i}\) form a holomorphic family on \((X_b)_{\mathrm{red}}\). Since this variety is projective, the flow takes values in the algebraic group \(\operatorname{Aut}^\circ((X_b)_{\mathrm{red}})\) \cite[\S1]{BrionAutomorphisms}. Its Zariski closure \(H_i\) lies in the affine stabilizer of \(x_i\) \cite[Lemma~A.1.5]{Kim}.

The \(H_i\) are connected commutative groups and centralize one another. By Borel's fixed-point theorem, \(\prod_i H_i\) has a fixed point on \((X_b)_{\mathrm{red}}\). Since \(\sum_i\C v_i=(\Gamma_0)_\C\), this point is fixed by \((\Gamma_0)_\C/\Gamma_0\).
\end{proof}

\begin{proposition}\label{prym:saturate}
The lattice generated by the primitive vectors \(v_i\) is saturated in \(\Gamma\), that is,
\[
 \Gamma\cap\sum_{i=1}^k\Q v_i=\bigoplus_{i=1}^k\Z v_i .
\]
\end{proposition}

\begin{proof}
The compact real torus \((\Gamma_0)_{\mathbb R}/\Gamma_0\) has the same fixed locus as its complexification. This locus is smooth and, after shrinking \(\Delta\), has finitely many components by properness. Their images are closed analytic subsets covering \(\{t_1=\cdots=t_k=0\}\) by Lemma~\ref{prym:periods}. Choose a component \(F\) whose image contains this stratum. At a general \(x\in F\) we have \(\rk d(f|_F)_x\ge n-k\).

The Hamiltonian vector fields of functions from the base are torus invariant, hence tangent to the symplectic fixed locus \(F\). Their Hamiltonians still Poisson commute on \(F\), so \(\rk d(f|_F)_x\le\dim F/2\). The compact torus acts faithfully on \(T_xX\) by equivariant linearization and connectedness of \(f^{-1}(\Delta)\). Its nonzero weights occur in opposite pairs, so
\[
 k\le\frac{\operatorname{codim}_X F}{2}
 =n-\frac{\dim F}{2}\le n-\rk d(f|_F)_x\le k .
\]
Thus \(f(F)=\{t_1=\cdots=t_k=0\}\). By faithfulness the weights generate the character lattice. Choosing one from each of the \(k\) pairs therefore gives a basis. Let \(e_1,\ldots,e_k\) be the dual basis of \(\Gamma_0\). We show that, after renumbering the branches, \(v_j=\pm e_j\).

Near \(b=f(x)\), choose local primitives \(\mu_j\) of the closed forms \(\alpha_{e_j}\) with \(\mu_j(b)=0\). In equivariant holomorphic Darboux coordinates \((z_j,w_j)\) for the opposite weight pairs, the symplectic form on each pair is \(dz_j\wedge dw_j\). Since \(d(f^*\mu_j)=\iota_{\xi_{e_j}}\sigma\), we have
\[
 \xi_{e_j}=2\pi\mathrm{i}(z_j\partial_{z_j}-w_j\partial_{w_j}),\qquad
 f^*\mu_j=2\pi\mathrm{i}z_jw_j .
\]
Since \(df_x\) vanishes on the nonzero weight spaces, the chain rule in local coordinates on the base gives
\[
 \alpha_{e_j}(b)\bigl((\partial_{z_i}\partial_{w_i} f)(x)\bigr)
 =\partial_{z_i}\partial_{w_i}(f^*\mu_j)(x)
 =2\pi\mathrm{i}\delta_{ij}.
\]
Thus the \(d\mu_j(b)\) are independent. Since \(f^*\mu_j\) vanishes on \(F\), they span the annihilator of the \((n-k)\)-dimensional space \(df_x(T_xF)\).

Complete \(\mu_1,\ldots,\mu_k\) to coordinates on the base by functions \(u_1,\ldots,u_{n-k}\). The \(d(f^*u_a)\) are independent on \(T_xF\), so the \(f^*u_a\) together with the \(z_i,w_i\) form part of a coordinate system near \(x\). It follows from \(f^*\mu_i=2\pi\mathrm{i}z_iw_i\) that the fixed locus \(\{z_j=w_j=0\}\) of the circle generated by \(e_j\) maps onto a neighbourhood of \(b\) in \(\{\mu_j=0\}\).

Since \(B^\circ\) has complement of codimension at least two, we may choose a general point \(b'\in B^\circ\) of this neighbourhood and an \(e_j\)-fixed point \(x'\in X_{b'}\). As \(e_j\in\sum_i\Q v_i\), the construction in Lemma~\ref{prym:periods} shows that \(\xi_{e_j}|_{X_{b'}}\) is induced by an element of
\[
 \im\bigl(\operatorname{Lie}(J_{b'})\to\operatorname{Lie}(G_{b'})\bigr)
 \cap\operatorname{Lie}(\operatorname{Stab}_{G_{b'}}(x')) .
\]
This element is nonzero since \(\alpha_{e_j}(b')\ne0\) and \(f\) has a smooth point over \(b'\). If \(p\) were smooth over \(b'\), the image of \(J_{b'}\) would be an abelian variety and would meet the affine stabilizer in a finite group. Thus each \(\{\mu_j=0\}\) lies in the discriminant of \(p\). These \(k\) divisors are distinct, so after renumbering we have \(\{\mu_j=0\}=\{t_j=0\}\).

The identity component of the stabilizer of \(x'\) and the image of the gluing torus \(\mathbb G_m\to J_{b'}\to G_{b'}\) are connected affine subgroups of \(G_{b'}^\circ\). Thus both \(\xi_{e_j}\) and \(\xi_{v_j}\) on \(X_{b'}\) are induced by elements of \(\operatorname{Lie}((G_{b'}^\circ)_{\mathrm{aff}})\). By Lemma~\ref{prym:extend} this space has dimension at most one. Contracting with \(\sigma\) at a smooth point of \(X_{b'}\), we obtain
\[
 \dim_\C\langle\alpha_{e_j}(b'),\alpha_{v_j}(b')\rangle\le1 .
\]
Since \(\alpha_{e_1},\ldots,\alpha_{e_k}\) remain independent near \(b\), we have \(\Q e_j=\Q v_j\). Both vectors are primitive in \(\Gamma_0\), hence \(v_j=\pm e_j\).
\end{proof}

\subsection{Monodromy of the double covers}

In this subsection and the next, let \(S\to\PP^2\) be a double cover branched along a smooth sextic \(D\). For \(m\ge4\), identify \(\PP^n\) with \(|\mathcal O_{\PP^2}(m)|\), where \(n=m(m+3)/2\). Let \(C_u\in\PP^n\) be smooth and transverse to \(D\), and let \(C'_u\to C_u\) be its pullback to \(S\). Write \(N=H_1(C'_u,\Z)\) and \(N^-=\ker(1+\iota)\), where \(\iota\) is the involution of the cover. Denote the intersection pairing on \(N\) by \(E\).

The singular covering curves occur along two divisors.
\begin{enumerate}
\item At a general point of the first component, the plane curve is smooth and has a single simple tangency to \(D\). The covering curve has one node. Its vanishing circle \(\beta\) lies over an arc joining the two colliding branch points. The involution interchanges the two lifts of the arc, so \(\iota\beta=-\beta\).
\item At a general point of the second component, the plane curve has a single node off \(D\) and meets \(D\) transversely. The covering curve has two nodes, with disjoint vanishing circles \(\alpha,\iota\alpha\). Write \(\delta=\alpha-\iota\alpha\).
\end{enumerate}
Let \(N_\beta,N_\delta\subset N^-\) be the \(\Z\)-spans of the cycles of types \(\beta\) and \(\delta\), respectively, transported to \(u\) along all paths.

\begin{lemma}\label{prym:vanishing-cycles}
Up to sign, monodromy acts transitively on the cycles of each type. On \((N^-)_\Q\), we have \(\im(T_\beta-1)=\Q\beta\) and \(\im(T_\delta-1)=\Q\delta\). Moreover,
\begin{equation}\label{prym:spans}
 (1-\iota)N=2N_\beta+N_\delta .
\end{equation}
\end{lemma}

\begin{proof}
Marking the point of tangency to \(D\) gives a projective bundle over \(D\), and marking the singular point of a plane curve gives one over \(\PP^2\). Since \(\mathcal O_{\PP^2}(m)\) separates second jets at one point and first jets at two points, a general curve in the first family is smooth with one simple tangency to \(D\), and a general curve in the second has one ordinary node off \(D\) and meets \(D\) transversely. Both divisors are therefore irreducible, and monodromy acts transitively up to sign on each type of vanishing cycle.

In either degeneration the normalization of the covering curve is connected, since its map to the normalized plane curve is a branched double cover. Thus the vanishing circles at the nodes are independent.

For \(x\in(N^-)_\Q\), we have \(E(x,\iota\alpha)=-E(x,\alpha)\), so \(E(x,\delta)=2E(x,\alpha)\). The two nodes over a plane node have the same smoothing parameter, vanishing to order one. Thus Picard--Lefschetz gives
\[
 T_\beta x=x+E(x,\beta)\beta,\qquad
 T_\delta x=x+\tfrac12 E(x,\delta)\delta .
\]
Here \(E\) is given the sign for which the first formula holds. It is nondegenerate on \((N^-)_\Q\), since the two eigenspaces of \(\iota\) are orthogonal.

A general pencil meets both divisors transversely and has simple base points off \(D\). Blowing up the base points of the induced pencil on \(S\) gives a simply connected surface, and each exceptional curve is a section. By van Kampen, the first homology of the blowup is \(N\) modulo the subgroup generated by the vanishing cycles. The two nodes over a plane node lie in disjoint Morse neighbourhoods and give separate relations at the same critical value. Thus the vanishing cycles generate \(N\), and applying \(1-\iota\) gives \eqref{prym:spans}.
\end{proof}

\subsection{Degenerations of double covers}

\begin{lemma}\label{lem:all-contact-sextics}
Let \(\mathcal S\) be the space of smooth plane sextic curves. There is a nonempty \(\operatorname{PGL}_3\)-invariant Zariski open subset \(\mathcal S^\circ\subset\mathcal S\) such that each \(D\in\mathcal S^\circ\) admits a smooth plane cubic curve \(C_0\) with
\[
 C_0\cap D=2R,\qquad
 \mathcal O_{C_0}(3)(-R)\not\simeq\mathcal O_{C_0},
\]
where \(R\) is reduced.
\end{lemma}

\begin{proof}
Fix a smooth plane cubic curve \(C_0\) and a nontrivial \(\tau\in\operatorname{Pic}^0(C_0)[2]\). Let \(R\) be the zero divisor of a general section of \(\mathcal O_{C_0}(3)\otimes\tau\). It consists of nine distinct points. Lift the square of this section to a sextic equation, using \(H^1(\PP^2,\mathcal O(3))=0\). Varying the lift by multiples of the equation of \(C_0\) gives a smooth plane sextic curve \(D\) by Bertini off \(R\) and variation of the normal derivative along \(R\).

Consider the incidence of plane cubic and sextic curves with nine marked ordinary tangencies. Let \(F_0\) define \(C_0\). At each contact the derivative of \(F_0|_D\) in a local coordinate on \(D\) has a simple zero, so the derivative equations determine the marked points locally along \(D\). The differential of the remaining equations in the cubic direction is given by
\[
H^0(\PP^2,\mathcal O(3))/\langle F_0\rangle
 \xrightarrow{\ \sim\ }H^0(C_0,\mathcal O_{C_0}(3))
 \longrightarrow H^0(R,\mathcal O_R(3)).
\]
The last map is surjective since \(H^1(C_0,\mathcal O_{C_0}(3)(-R))=H^1(C_0,\tau)=0\).

Hence the projection to \(\mathcal S\) is submersive at the marked pair \((C_0,D)\). The condition \(h^0(C_0,\mathcal O_{C_0}(3)(-R))=0\) is open by semicontinuity. The image of this open locus is dense, constructible and \(\operatorname{PGL}_3\)-invariant. Take \(\mathcal S^\circ\) to be its interior.
\end{proof}

\begin{proposition}\label{prym:exclude}
Let \(m\ge4\) and let \(S\to\PP^2\) be the double cover branched along \(D\in\mathcal S^\circ\). For the generic point \(\eta\) of \(|\mathcal O_{\PP^2}(m)|\simeq\PP^n\), write \(C\) for the corresponding curve and \(C'\to C\) for its pullback to \(S\).

Let \(X\) be a smooth complex projective variety with a holomorphic symplectic form and let \(f\colon X\to\PP^n\) be a flat projective Lagrangian fibration with connected fibres. Suppose that the fibre of \(f\) over a general point of each irreducible hypersurface in \(\PP^n\) has a component of multiplicity one. Then the abelian variety \(A_\eta\) of translations of \(X_\eta\) is not isogenous to \(\operatorname{Prym}(C'/C)\) over \(\eta\).
\end{proposition}

\begin{proof}
Choose \(C_0\) and \(R\) as in Lemma~\ref{lem:all-contact-sextics}. Let \(C_1\) be a general smooth curve of degree \(m-3\), transverse to \(C_0\) and \(D\) and disjoint from \(R\). Write \(\Sigma=C_0\cap C_1\). The normalization of the double cover of \(C_0\) is the connected \'etale cover defined by the nontrivial class \(\tau=\mathcal O_{C_0}(3)(-R)\). The double cover of \(C_1\) is connected since it is branched.

The pullback of \(C_0\cup C_1\) has one node over each \(r\in R\) and two over each \(p\in\Sigma\). The two nodes over \(p\) have the same smoothing parameter because the double cover is analytically split near \(p\). Up to nonzero scalars, the differentials of the smoothing parameters are evaluations at \(R\cup\Sigma\). They are independent since both restriction maps
\[
 H^0(\PP^2,\mathcal O(m))\longrightarrow H^0(C_0,\mathcal O_{C_0}(m))
 \longrightarrow H^0(R\cup\Sigma,\mathcal O_{R\cup\Sigma}(m))
\]
are surjective. Indeed, \(H^1(\PP^2,\mathcal O(m-3))=0\) and \(\mathcal O_{C_0}(m)(-R-\Sigma)\simeq\tau\) with \(H^1(C_0,\tau)=0\).

The universal family of covering curves is flat as a family of relative effective Cartier divisors. Its open locus \(B'\) of connected nodal fibres contains \([C_0\cup C_1]\), where the discriminant has the local form of Subsection~\ref{sec:saturation}.

Suppose there is an isogeny \(\operatorname{Prym}(C'/C)\to A_\eta\) over \(\eta\). It extends over a dense open subset \(V\) of the locus of smooth plane curves transverse to \(D\), with \(f\) smooth over \(V\). Choose \(u\in V\) near \([C_0\cup C_1]\).

On \(C'_u\), write \(\beta_r\) for the vanishing circle over \(r\in R\). For \(p\in\Sigma\), orient \(\alpha_p,\iota\alpha_p\) as boundary circles on the \(C_0\) side and write \(\delta_p=\alpha_p-\iota\alpha_p\).

Cutting along the vanishing circles gives the two connected punctured normalizations. Their oriented boundaries generate all relations among the vanishing cycles. At each \(r\in R\) the two boundary circles contribute opposite classes, so every relation is a multiple of
\[
 \sum_{p\in\Sigma}(\alpha_p+\iota\alpha_p)=0 .
\]
In particular the \(\beta_r\) and \(\delta_p\) are independent.

Let \(C_0^\circ\) be obtained by removing small open disks about \(R\cup\Sigma\) from \(C_0\). The connected unramified double cover of \(C_0^\circ\) persists in the nearby smooth cover. Choose one oriented lift of each boundary circle, taking \(\alpha_p\) over \(p\in\Sigma\). Their sum maps to the boundary class in \(H_1(C_0^\circ,\Z)\), which is zero.

Let \(G=\pi_1(C_0^\circ)\) and let \(H\triangleleft G\) be the subgroup of index two corresponding to the cover. The group \(G/[G,H]\) is abelian since the image of \(H\) is central and \(G/H\) is cyclic. Hence
\[
 \ker(H_{\mathrm{ab}}\to G_{\mathrm{ab}})
 =[G,H]/[H,H]=(1-\iota)H_{\mathrm{ab}} .
\]
The two lifts over \(r\in R\) bound an annulus and represent \(\pm\beta_r\). The boundary relation on the \(C_0\) side gives \(\sum_{p\in\Sigma}\alpha_p=\tfrac12\sum_{p\in\Sigma}\delta_p\). Mapping the sum of the chosen lifts to \(N\), we obtain
\begin{equation}\label{prym:lifts}
 \frac12\sum_{p\in\Sigma}\delta_p+\sum_{r\in R}\varepsilon_r\beta_r
 \ \in\ (1-\iota)N,\qquad \varepsilon_r\in\{1,-1\}.
\end{equation}

Let \(\Gamma\subset (N^-)_\Q=H_1(\operatorname{Prym}(C'_u/C_u),\Q)\) be the inverse image of \(H_1(A_u,\Z)\) under the isomorphism induced by the isogeny.

The inclusion of \(V\) in the transverse locus induces a surjection on fundamental groups, so \(\Gamma\) is invariant under monodromy on the whole transverse locus.

Since \((1-\iota)N\) and \(\Gamma\) are commensurable, there is a least rational \(c>0\) with \(c(1-\iota)N\subseteq\Gamma\).

The composite \(\operatorname{Pic}^0(C')\xrightarrow{1-\iota}\operatorname{Prym}(C'/C)\to A_\eta\) is surjective. By Lemma~\ref{prym:vanishing-cycles}, the images of \(T_{\beta_r}-1\) and \(T_{\delta_p}-1\) on \(\Gamma_\Q\) are the independent lines \(\Q\beta_r\) and \(\Q\delta_p\), respectively.

Multiply~\eqref{prym:lifts} by \(c\). The resulting class lies in \(\Gamma\), so by Proposition~\ref{prym:saturate} each of its components along the above lines lies in \(\Gamma\). Thus \(c\beta_r\in\Gamma\) for \(r\in R\) and \(\tfrac c2\delta_p\in\Gamma\) for \(p\in\Sigma\). Both types occur since \(m\ge4\). By transitivity and~\eqref{prym:spans},
\[
 \frac c2(1-\iota)N=cN_\beta+\frac c2 N_\delta\subseteq\Gamma,
\]
contrary to the minimality of \(c\).
\end{proof}

\subsection{Choice of period and proof of Theorem~\ref{thm:main}}

\begin{lemma}\label{lem:prym-periods}
Suppose \(n\ge10\) and \(b_2=23\). The family in Lemma~\ref{lem:projective-model} has a member with \(\rho(X)=2\) for which the Hodge group of \(T\) is \(\operatorname{SO}(T)\) and the branch sextic of every double plane arising in Proposition~\ref{prop:double-plane} belongs to the open set \(\mathcal S^\circ\) of Lemma~\ref{lem:all-contact-sextics}.
\end{lemma}

\begin{proof}
For each such double plane, let \(\pi:S\to Z\) be the contraction of Proposition~\ref{prop:double-k3} and let \(h\) be the pullback to \(Z\) of the line class on \(\PP^2\). Since \(\iota^*h=h\), Theorem~\ref{thm:surface-cover}(2) gives
\[
 T\hookrightarrow H^2(S,\Q)^-\xrightarrow{\ \pi_*\ }h^\perp\subset H^2(Z,\Q).
\]
The kernel of the composite consists of rational \((1,1)\)-classes in \(T\), hence is zero. Both \(T\) and \(h^\perp\) have rank \(21\), so \(T\simeq h^\perp\) as Hodge structures.

Smooth plane sextic curves have finite projective stabilizers. Choose countably many transverse polydisks \(P\) of dimension \(27-8=19\) whose \(\operatorname{PGL}_3\)-translates cover \(\mathcal S\). By invariance of \(\mathcal S^\circ\) and the local product with the orbit, \(\dim(P\setminus\mathcal S^\circ)\le18\). The period map for marked polarized double planes is holomorphic on \(P\) \cite[Chapter~6, Proposition~2.3]{HuybrechtsK3}, so the image of \(P\setminus\mathcal S^\circ\) has real Hausdorff dimension at most \(36\).

The period map in Lemma~\ref{lem:projective-model} has open image in a domain of real dimension \(38\). For \(\rho(X)=2\), \(T\) is the orthogonal complement of the two fixed classes. There are only countably many rational identifications \(h^\perp\simeq T\). The images of the excluded periods under these identifications therefore meet the domain in a set of measure zero. Choose a period outside this set and the exceptional loci for the Picard number and the Hodge group.
\end{proof}

\begin{proof}[Proof of Theorem~\ref{thm:main}]
For a K3 surface \(S\) and \(n\ge2\), we have \(b_2(S^{[n]})=23\) by~\cite{Beauville83}. It therefore suffices to prove that \(X\) is of \(K3^{[n]}\)-type whenever \(b_2(X)\ge23\).

Suppose \(b_2(X)\ge23\). By~\cite[proof of Corollary~1.3]{EM} and~\cite[Corollary~A.3]{EFGMS}, we may replace \(X\) by a projective deformation admitting a Lagrangian fibration \(f\colon X\to B\). Corollary~\ref{cor:upper-bound} gives \(b_2(X)=23\).

We may now replace \(f\) by the deformation of Lemma~\ref{lem:prym-periods}. By Propositions~\ref{prop:hyperplanes} and~\ref{prop:curve-selection}, some evaluation map has a curve as its image. The cover in Theorem~\ref{thm:surface-cover} has degree \(e=1\) or \(2\). If \(e=1\), Proposition~\ref{prop:degree-one-type} shows that \(X\) is of \(K3^{[n]}\)-type.

Suppose \(e=2\). By Proposition~\ref{prop:double-plane}(1), \(n=m(m+3)/2\ge10\), so \(m\ge4\). Our choice of period ensures that the branch sextic \(R\) of \(Z\to\PP^2\) belongs to \(\mathcal S^\circ\). Since \(\rho(X)=2\), the multiplicity-one hypothesis of Proposition~\ref{prym:exclude} holds by~\cite[Corollary~1.2]{KOS}. Proposition~\ref{prym:exclude} therefore rules out the isogeny of Proposition~\ref{prop:double-plane}(2).
\end{proof}

\raggedbottom
\renewcommand{\bibliofont}{\small}

\end{document}